\documentclass[11pt]{article}
\usepackage[T1]{fontenc}
\usepackage{lmodern,microtype,amssymb,mathtools,amsthm,tikz}
\usepackage{enumitem}
\usepackage[letterpaper,hmargin=1.08in,top=1.05in,bottom=1.05in,headheight=15pt,headsep=17pt,footskip=30pt]{geometry}
\usepackage{hyperref}
\usepackage[capitalise,noabbrev]{cleveref}

\newtheorem{theorem}{Theorem}[section]
\newtheorem{lemma}[theorem]{Lemma}
\newtheorem{conjecture}[theorem]{Conjecture}
\newtheorem{proposition}[theorem]{Proposition}

\newtheorem{corollary}[theorem]{Corollary}
\theoremstyle{definition}

\numberwithin{equation}{section}

\AtBeginEnvironment{lemma}{\crefalias{theorem}{lemma}}
\AtBeginEnvironment{conjecture}{\crefalias{theorem}{conjecture}}
\AtBeginEnvironment{proposition}{\crefalias{theorem}{proposition}}
\AtBeginEnvironment{claim}{\crefalias{theorem}{claim}}
\AtBeginEnvironment{corollary}{\crefalias{theorem}{corollary}}
\AtBeginEnvironment{definition}{\crefalias{theorem}{definition}}

\crefname{conjecture}{Conjecture}{Conjectures}
\crefname{claim}{Claim}{claim}

\newcommand{\doi}[1]{\href{https://doi.org/#1}{\nolinkurl{doi:#1}}}

\newcommand{\peakarrow}[1]{\mathpalette\peakarrowaux{#1}}
\newcommand{\peakarrowaux}[2]{%
  \begingroup
  \setbox0=\hbox{$\mathsurround=0pt #1#2$}%
  \vbox{\offinterlineskip
    \hbox{\resizebox{\wd0}{!}{%
      \tikz[x=1pt,y=1pt,line width=.48pt,line join=miter]{%
        \draw (0,0) -- (5,2.45) -- (10,0);
        \draw (8.8,1.65) -- (10,0) -- (8,-.12);}}}%
    \kern.065\wd0
    \box0}%
  \endgroup}

\newcommand{\vp}{\varphi}
\newcommand{\floor}[1]{\lfloor{#1}\rfloor}
\newcommand{\ceil}[1]{\lceil{#1}\rceil}

\newcommand{\mc}{\mathcal}
\def\SN(#1){S_{#1}}
\newcommand{\pa}{\peakarrow}
\newcommand{\ora}{\overrightarrow}
\renewcommand{\wp}{\mathrm{wp}}
\newcommand{\ol}{\overline}

\title{A proof of the Chen--Lih--Wu conjecture on equitable coloring}
\author{
Ilkyoo Choi\thanks{Department of Mathematics, Hankuk University of Foreign Studies, Yongin-si, Gyeonggi-do, Republic of Korea.
 E-mail: \texttt {ilkyoo@hufs.ac.kr},
  Discrete Mathematics Group, Institute for Basic Science (IBS), Daejeon, Republic of Korea, and Center for AI and
Natural Sciences, Korea Institute for Advanced Study (KIAS), Seoul, Republic of Korea.
Supported by the Hankuk University of Foreign Studies Research Fund, the National Research Foundation of Korea
(NRF) grant funded by the Korea government (MSIT) (RS-2025-23324220), Institute for Basic Science (IBS-R029-C1), and the Korea Institute for Advanced Study (KIAS) grant funded by the Korea government.
}
\and
Kamil Sieniawski\thanks{Independent researcher, Pozna\'n, Poland.  E-mail: \texttt{research@sieniawski.dev}}
}

\date{}

\begin{document}

\maketitle

\begin{abstract}
A proper coloring is \emph{equitable} if the sizes of its color classes differ by at most $1$. 
We prove the 1994 conjecture of Chen, Lih, and Wu: for every $k\geq 3$, the only connected graphs with maximum degree at most $k$ that have  no equitable $k$-coloring are $K_{k+1}$ and, when $k$ is odd, $K_{k,k}$. 
As a corollary, we establish Meyer's 1973 conjecture that every connected graph of maximum degree $k$ has an equitable coloring with at most $k$ colors unless it is a complete graph or an odd cycle.
\end{abstract}

\section{Introduction}\label{sec:intro}

All graphs are finite and simple, which means no loops and no parallel edges.  
Given a graph $G$, let $V(G), E(G), \Delta(G)$ denote the vertex set, edge set, and maximum degree, respectively, of $G$.
Let $K_n$ denote the complete graph on $n$ vertices and let $K_{s,t}$ denote the complete bipartite graph with parts of sizes $s$ and $t$. 
A \emph{proper $k$-coloring} of a graph $G$ is a function  $\vp:V(G)\to\{1,\ldots,k\}$ such that $\vp(x)\neq\vp(y)$ for every edge $xy\in E(G)$. 
A proper $k$-coloring of $G$ is \emph{equitable} if every color class has size either $\floor{\frac{|V(G)|}{k}}$ or $\ceil{\frac{|V(G)|}{k}}$; in other words, any two color classes differ in size by at most $1$. 
For a recent survey on the literature of equitable coloring, see Kierstead, Kostochka, and Xiang~\cite{KKXsurvey}. 

The study of equitable coloring can be traced back to  a question about partitioning the vertex set of a graph into cliques. 
Suppose $G$ has $n=km$ vertices, and let $\ol{G}$ denote the complement of $G$. 
An equitable $k$-coloring of $G$ is precisely a partition of $V(\ol G)$ into $k$ cliques of order $m$.
Moreover, $\Delta(G)\le k-1$ if and only if $\delta(\ol G)\ge n-k=\left(1-\frac1m\right)n$, where $\delta(G)$ denotes the minimum degree of $G$.

For $m=2$ and $k\geq 2$, Dirac's theorem~\cite{Dirac52} gives a Hamiltonian cycle on an even number of vertices, guaranteeing the required perfect matching. 
For $m=3$, the Corr\'adi--Hajnal theorem~\cite{CH} gives $k$ vertex-disjoint cycles in a graph on $3k$ vertices; these cycles must have length $3$ so their vertices form a partition of the vertices.
In 1964, Erd\H{o}s conjectured that the same phenomenon occurs for every $m$.

\begin{conjecture}[{1964 Erd\H{o}s \cite{E}}]
\label{conj:erdos}
If $H$ is a graph on $n=km$ vertices with $\delta(H)\geq (1-\frac{1}{m})n$, then
$V(H)$ can be partitioned into $k$ cliques of order $m$. 
\end{conjecture}

In 1966, Zelinka~\cite{Zelinka66} proved \cref{conj:erdos} for $k\in\{2,3\}$.
Gr\"unbaum~\cite{Grun} proved it for $k=4$ for graphs with arbitrary order, not only divisible by $k$. 
He also reformulated the conjecture in terms of equitable coloring for graphs of arbitrary order.
In 1970, Hajnal and Szemer\'edi resolved~\cref{conj:erdos}, in the following form.

\begin{theorem}[1970 Hajnal and Szemer\'edi~\cite{HS}]
\label{thm:HSz}
Every graph $G$ has an equitable $k$-coloring whenever $k\geq \Delta(G)+1$. 
\end{theorem}

Shorter proofs of this fundamental theorem appear in~\cite{KK08,KKY2009}.
Kierstead, Kostochka, Mydlarz, and Szemer\'edi~\cite{KKMS10} gave a fast algorithm for finding such a coloring.

The threshold $\Delta(G)+1$ for the number of colors is sharp, since the complete graph $K_{k+1}$ does not have even a proper $k$-coloring. 
For proper coloring, Brooks' theorem~\cite{Brooks} states that every connected graph $G$ has a proper $\Delta(G)$-coloring unless $G$ is a complete graph or an odd cycle.
Meyer conjectured that besides the two aforementioned exceptions, every connected graph $G$ has an equitable $k$-coloring for some $k\leq \Delta(G)$. 

\begin{conjecture}[1973 Meyer \cite{Meyer}]
\label{conj:meyer}
Every connected graph $G$ other than a complete graph or an odd cycle has
an equitable $k$-coloring for some $k\le\Delta(G)$.
\end{conjecture}

In 1994, Chen, Lih, and Wu~\cite{CLW} strengthened Meyer's conjecture by
asking for an equitable coloring with exactly $\Delta(G)$ colors. 
The two parts of $K_{k,k}$ give an equitable $2$-coloring. 
In an equitable $k$-coloring of $K_{k,k}$, each color class would consist of two vertices from the same part. 
When $k$ is odd, this is impossible.
Chen, Lih, and Wu conjectured that, for $k\ge 3$, this
parity obstruction and the complete graph $K_{k+1}$ are the only exceptions.

\begin{conjecture}[1994 Chen, Lih, and Wu~\cite{CLW}]
\label{conj:main}
Let $k\ge 3$. Every connected graph $G$ with $\Delta(G)\le k$ has an equitable $k$-coloring unless $G=K_{k+1}$ or $k$ is odd and $G=K_{k,k}$.
\end{conjecture}

Equitable $k$-colorings of  components of a disconnected graph can be combined into an equitable $k$-coloring of the entire graph by permuting the colors within each component. 
Together with Brooks' theorem, this gives the following equivalent formulation of \cref{conj:main}.

\begin{conjecture}[1994 Chen, Lih, and Wu~\cite{CLW}]
\label[conjecture]{conj:CLW}
Let $k\ge 3$. If $G$ is a $k$-colorable graph with $\Delta(G)\le k$, then
either $G$ has an equitable $k$-coloring or $k$ is odd and $G$ contains
$K_{k,k}$.
\end{conjecture}

Chen, Lih, and Wu~\cite{CLW} proved the conjecture for $k=3$ and for graphs on at most $2k$ vertices. 
Kierstead and Kostochka proved the case $k=4$~\cite{KK12} and for graphs on at most $4k$ vertices~\cite{KK15}. 
Cheng, Li, Sun, and Wang~\cite{CLSW} proved the conjecture for graphs on  sufficiently many vertices with maximum degree linear in terms of the number of vertices. 
Lih and Wu~\cite{MR1391262} proved the conjecture for bipartite graphs, and Yap and Zhang \cite{YZ1} proved the conjecture for outerplanar graphs.
After a sequence of improvements by~\cite{YZ2,KitThesis,Na12}, Kostochka, Lin, and Xiang \cite{KLX} confirmed the conjecture for planar graphs when $k\geq8$.
See the survey for more related results~\cite{KKXsurvey}.

We prove \cref{conj:main} in full. 

\begin{theorem}
\label{thm:main}
Let $k\ge3$. Every connected graph $G$ with $\Delta(G)\le k$ has an
equitable $k$-coloring unless $G=K_{k+1}$ or $k$ is odd and $G=K_{k,k}$.
\end{theorem}

\cref{conj:meyer} follows from \cref{thm:main}. 
Indeed, one may take $k=\Delta(G)$ except when $G=K_{k,k}$ for odd $k$, in which case there is an equitable $2$-coloring.

We end this section with common preliminaries and classical lemmas used in the proof.
We provide more essential definitions and an outline of the proof in \cref{sec:setup}.

\subsection{General notation and tools}\label{sec:prelim}

For a graph $G$, write $|G|=|V(G)|$ and $e(G)=|E(G)|$.
For $v\in V(G)$ and $X\subseteq V(G)$, let $N_X(v)=N_G(v)\cap X$ and $d_X(v)=|N_X(v)|$.
A vertex $v$ \emph{sees} a vertex set $X$ if $v$ has a neighbor in $X$ and \emph{misses} $X$ otherwise.
For disjoint vertex sets $X,Y\subseteq V(G)$, let $G[X,Y]$ denote the bipartite graph with vertex
set $X\cup Y$ and all edges of $G$ between $X$ and $Y$.

A \emph{block} of a graph is a maximal connected subgraph that has no cut-vertex.
In a connected graph with at least two blocks, an \emph{end block} is a block containing exactly one
cut-vertex of the graph.
A \emph{strong component} of a digraph is a maximal set of vertices in which every vertex can reach
every other by a directed path.
A \emph{sink component} is a strong component with no arc to a vertex outside it.

A \emph{list assignment} on a graph $G$ assigns a set $L(v)$ of \emph{available colors} to each
$v\in V(G)$. An \emph{$L$-coloring} of $G$ is a proper coloring $\vp$ such that $\vp(v)\in L(v)$
for every $v\in V(G)$.
A connected graph in which every block is a complete graph or an odd cycle is a
\emph{Gallai tree}.

We use the following classic results. 

\begin{theorem}[Brooks~\cite{Brooks}]\label{thm:brooks}
If $G$ is a connected graph that is neither a complete graph
nor an odd cycle, then $G$ admits a proper $\Delta(G)$-coloring.
\end{theorem}

Consequently, if $p\ge3$, then every graph of maximum degree at most $p$ with no $K_{p+1}$-component is $p$-colorable.

\begin{theorem}
[Borodin~\cite{Borodin}, Erd\H{o}s, Rubin, and Taylor~\cite{ERT}]
\label{thm:degree-choosability}
Let $G$ be a connected graph with a list assignment $L$ on $G$ where $|L(v)|\ge d_G(v)$ for every $v\in V(G)$.
If either $G$ is not a Gallai tree or some $v\in V(G)$ satisfies $|L(v)|>d_G(v)$, then  $G$ has an $L$-coloring. 
\end{theorem}
\begin{proof}
The degree-choosability theorem of Borodin~\cite{Borodin} and Erd\H{o}s, Rubin, and Taylor~\cite{ERT} implies the case when $G$ is not a Gallai tree. 
For the second, choose $v$ with $|L(v)|>d_G(v)$ and color the
vertices in order of decreasing distance from $v$. Each vertex
other than $v$ has an uncolored neighbor closer to $v$, so it has an available color. 
The extra color at $v$ permits the last step.
\end{proof}

\begin{lemma}
\label{lem:few-forbidden}
Let $m\le r$, with $r\ge1$. If fewer than $r$ of the pairs between
$m$ vertices and $r$ colors are forbidden, the vertices can be given
distinct permitted colors.
\end{lemma}
\begin{proof}
Number the vertices $1,\ldots,m$ and the colors
$0,\ldots,r-1$.
For each $j\in\{0,\ldots,r-1\}$, let $\vp_j$ be the assignment $\vp_j(i)=i+j$ modulo $r$.
Since $m\le r$, each $\vp_j$ assigns distinct colors to the $m$ vertices.
A forbidden pair $(i,c)$ rules out exactly the assignment $\vp_j$ with $j\equiv c-i\pmod r$.
Since there are fewer than $r$ forbidden pairs, at least one assignment remains.
\end{proof}

\begin{theorem}[Hall~\cite{Hall}]\label{thm:hall}
A bipartite graph with parts $X,Y$ has a matching covering $Y$ if and only if each $S\subseteq Y$
has at least $|S|$ neighbors in $X$.
\end{theorem}

\begin{theorem}[Menger~\cite{Dirac}]\label{thm:menger}
Let $\ora{\mc D}$ be a digraph with $S,T\subseteq V(\ora{\mc D})$.
The maximum number of pairwise vertex-disjoint directed paths from $S$ to $T$ equals the minimum size of a vertex subset meeting every such path. 
\end{theorem}


\section{The main idea and an outline}\label{sec:setup}

Suppose a partial proper coloring leaves one vertex $y$ uncolored, and all
color classes have the same size except for one that is smaller by $1$. 
If $y$ has no neighbor in the smaller class, then we can move $y$ there to obtain an equitable coloring.
Following the method and terminology of Kierstead and
Kostochka~\cite{KK08,KK10,KK12,KK15}, we introduce an auxiliary digraph, which we call the \emph{recoloring digraph}, in
\cref{sec:auxdigraph}.
An arc records a possible move between classes. 
Shifting vertices along a directed path from a full
class $C$ to the smaller class makes  $C$ the new smaller class. 
If $y$ misses the vertices remaining in $C$, then we can move $y$ there and complete the equitable coloring.
Our main idea is to move several vertices into the smaller class together. 
In \cref{sec:outline}, we explain when such an exchange would give an equitable coloring and how this leads to a contradiction.

\subsection{The recoloring digraph}
\label{sec:auxdigraph}

Let $k,s$ be positive integers and let $G$ be a graph on $ks$ vertices.
We call a color class \emph{tiny}, \emph{small}, \emph{full}, \emph{large} if its size is $s-2$, $s-1$, $s$, $s+1$, respectively.
A partial proper $k$-coloring of $G$ is \emph{almost equitable} if exactly one vertex is uncolored
and every color class is full except one, which is small.
A proper $k$-coloring of $G$ is
\emph{nearly equitable} if every color class is full except two, one small and one large.

For a (partial) proper coloring $\vp$ of $G$, define the \emph{recoloring digraph} $\ora{\mc R}(G,\vp)$ as follows.
There is one vertex for each color, which we identify with its color class. 
For distinct classes $C,C'$, there is an arc $C\to C'$ if some $x\in C$ misses $C'$; such a vertex $x$ is a \emph{witness} for the arc.

For a nearly equitable or an almost equitable coloring $\vp$, let $R$ denote its small class. A class is \emph{accessible} if it has
a directed path to $R$ in $\ora{\mc R}(G,\vp)$, and
\emph{inaccessible} otherwise. In particular, $R$ is accessible.
A witness for an arc $C\to C'$ is \emph{movable} (to $C'$) if $C'$ is accessible. 
A full accessible class $T$ is \emph{terminal} if every
other accessible class has a directed path to $R$ in
$\ora{\mc R}(G,\vp)-T$.

Let $\ora{P}=C_0\to C_1\to\cdots\to C_m$ be a  directed
path in $\ora{\mc R}(G,\vp)$ with $m\ge1$. For each $i<m$, choose
a witness $x_i\in C_i$ for the arc $C_i\to C_{i+1}$.
\emph{Shifting witnesses along $\ora{P}$} refers to moving $x_i$ from $C_i$ to $C_{i+1}$ for each $i$ from $m-1$ to $0$ in this order. 
Each move is proper because its target still contains only vertices of the original class $C_{i+1}$, which $x_i$ misses.
If $C_m=R$ and $C_0$ is full, then $C_0-x_0$ is small, $R+x_{m-1}$ is full, and all other classes keep their sizes.
If $\vp$ is nearly equitable, $C_m=R$, and $C_0$ is large, then
the resulting coloring is equitable.

Let $\mc A(\vp)$ be the family of accessible classes of $\vp$.
Put $A=\bigcup\mc A(\vp)$, $B=V(G)\setminus A$, $a=|\mc A(\vp)|$, and $b=k-a$.
For $x\in C\in\mc A(\vp)$ and $y\in B$, we say that $x$ and $y$ are \emph{solo neighbors} of each other if $N_C(y)=\{x\}$.
Write $S_x=\{y\in B:N_C(y)=\{x\}\}$ for the set of solo neighbors of $x$ in $B$, and define $\SN(C)=\bigcup_{x\in C}S_x$ to be the set of
vertices in $B$ with a solo neighbor in $C$.

For an almost equitable coloring, $B$ consists of the uncolored
vertex and the vertices of the $b$ inaccessible classes.
In particular, $|A|=as-1$ and $|B|=bs+1$.
If $b\ge1$, then a vertex $y\in B$ is \emph{good} if $G[B-y]$ admits an equitable $b$-coloring.

\subsection{Outline of the proof}\label{sec:outline}

In \cref{sec:extremal}, we choose a least counterexample $\hat G$ on
$\hat k\hat s$ vertices and an extremal coloring that gives a partition $(\hat A,\hat B)$ of
$V(\hat G)$ for which every vertex of $\hat B$ is good; thus any $y\in\hat B$ can be left uncolored while the accessible classes stay fixed. 
Let $\hat a$ and $\hat b$
be the numbers of accessible and inaccessible, respectively, classes in the coloring. 
By \cref{lem:4}, $\hat b\ge1$. 
Indeed, if all $\hat k$ classes were accessible, the uncolored vertex $y$ would have to see each of them. 
Since $d_{\hat G}(y)\leq \hat k$, $y$ has exactly one neighbor in each class. 
By \cref{lem:1}\textup{(ii)}, these neighbors form a $\hat k$-clique, which implies $\hat G$ has a $(\hat k+1)$-clique, a contradiction. 

In \cref{sec:incidence}, we use exchanges on trees to show that,
when $\hat b\ge2$, every terminal class contains a movable vertex
with at least $2\hat b+1$ neighbors in $\hat B$.
Such a vertex misses at least $\hat b$ other accessible classes, giving us several
choices for where to move it (\cref{lem:5}\textup{(ii)}). 
In \cref{sec:closed}, we show how to make any accessible class small by a recoloring that preserves the accessible colors and the partition
$(\hat A,\hat B)$ (\cref{lem:11}\textup{(i)}).
We apply these recolorings to members of single-exit families of terminal
classes, defined in \cref{sec:single-exit}.
For each such terminal class $T$, \cref{lem:deficient-exchange}\textup{(i)}
gives, for certain independent sets $Y\subseteq\hat B$, a matching $M$ between $Y$ and the low vertices of $T$ that covers $Y$; low and medium vertices are defined in \cref{sec:single-exit}.

If no such matching exists, then choose an inclusion-minimal deficient set
$U\subseteq Y$ by \cref{thm:hall}. 
Let $N$ be the set of low vertices in $T$ with a neighbor in $U$. Then $|N|=|U|-1$.
By exchanges and the recoloring in \cref{lem:routing}, we make the class of color $T$ small so that $N$ is the set of all neighbors of $U$ in the resulting class. 
In the class of color $T$, replacing $N$ by the independent set $U$ then gives a full independent class. 
We complete the equitable coloring by coloring $(\hat B\setminus U)\cup N$ equitably with the remaining
colors, a contradiction.
When $\hat b=1$, the matching requires at least $\hat s-1$ distinct
low vertices in a terminal class that has at most $\hat s-2$.
Thus $\hat b\ge2$ (\cref{lem:one}).

In \cref{sec:matching}, we count each vertex of $Y$ once at $T$ because the matching $M$ assigns it a distinct low neighbor in $T$. 
Since $T$ has at most $\hat s-2$ low vertices by \cref{lem:14}\textup{(i)}, we have $|Y|\le\hat s-2$. 
We also count certain additional vertices $y\in\hat B\setminus Y$ for which \cref{lem:deficient-exchange}\textup{(ii)} gives a matching covering $Y\cup\{y\}$ using low or medium vertices of $T$.
 Different additions may use the same neighbor, so each counts with a smaller weight. 
The degree bound in the proof of \cref{lem:12} shows that weight $\frac{1}{2\hat b-1}$ keeps the total at $T$ at most $\hat s-2$ for the permitted additions. 
In \cref{lem:20}, we use the components of $\hat G[\hat B]$ to choose the sets $Y$ and the additional vertices across several classes. 
Applying this count to terminal classes, repeating some when necessary, gives a total greater than the sum of their upper bounds. 
This is the final contradiction.


\section{Extremal colorings}\label{sec:extremal}

We seek an almost equitable coloring of a least counterexample in which we can leave any vertex outside the accessible classes uncolored while keeping those classes fixed. 
We obtain such a coloring by exchanging the uncolored vertex with a neighbor. 
When a later exchange makes all accessible classes full, we must color
the remaining vertices with the inaccessible colors so that these classes
are full as well. 
We fix the counterexample first and then choose a fixed partition of its vertices at the end of this section. 

\subsection{A minimum counterexample}\label{sec:minimum}

For $k\ge3$, a graph $G$ is \emph{$k$-admissible} if
$\Delta(G)\le k$, no component of $G$ is $K_{k+1}$, and when $k$ is odd, also no component of $G$ is $K_{k,k}$.
Note that every subgraph of a $k$-admissible graph is
$k$-admissible.

\cref{thm:main} is equivalent to the statement
that every $k$-admissible graph has an equitable $k$-coloring.
Indeed, if every component of a graph has an equitable
$k$-coloring, then the entire graph has an equitable
$k$-coloring.
To see this, let $\vp_j$ be an equitable $k$-coloring of the  $j$th component. 
Suppose $\vp_1\cup\cdots\cup\vp_i$ is an equitable $k$-coloring.
Permute the colors of $\vp_{i+1}$ so that as many of its larger color classes as possible receive the colors of the smaller color classes of $\vp_1\cup\cdots\cup\vp_i$. 
Now, $\vp_1\cup\cdots\cup\vp_{i+1}$ is an equitable $k$-coloring since the sizes of the resulting color classes differ by at most $1$.

Moreover, it suffices to consider $k$-admissible graphs 
whose order is divisible by $k$.
For a $k$-admissible graph $H$, choose $0\le p<k$ such that
$|H|+p$ is divisible by $k$.
Let $G$ be the disjoint union of $H$ and $K_p$, so $G$ is $k$-admissible and $|G|$ is divisible by $k$.
Restricting an equitable $k$-coloring of $G$ to $H$ gives an equitable $k$-coloring of $H$.

Suppose there is a counterexample to \cref{thm:main}, and choose the least $\hat k\ge3$ for which there is a counterexample.
Among all $\hat k$-admissible graphs with no equitable $\hat k$-coloring and whose order is divisible by $\hat k$, choose $\hat G$ minimizing first $\hat s=\frac{|\hat G|}{\hat k}$ and then minimizing $e(\hat G)$.
The following proposition collects results of Kierstead and Kostochka about $\hat G$.

\begin{proposition}
[Kierstead and Kostochka~\cite{KK12}]
\label{prop:structure}
For the least counterexample $\hat G$ on $\hat k\hat s$ vertices, the following hold.
\begin{enumerate}[label=\textup{(\roman*)}]
    \item $\hat k\ge5$. 
    \item $\hat G$ contains none of $K_{\hat k+1}-e$,
    $K_{\hat k,\hat k}-e$, and $K_{\hat k}$ as a subgraph, where $e$ is any
    edge of the indicated graph.
    \item Every vertex of $\hat G$ outside a $(\hat k-1)$-clique has at most
    one neighbor in that clique.
\end{enumerate}
\end{proposition}
\begin{proof}
Since $\hat G$ is $\hat k$-admissible, $\hat G$ has a proper $\hat k$-coloring by \cref{thm:brooks}.
Thus $\hat G$ satisfies the minimality assumptions in~\cite[Section~2]{KK12}.
For (i), $\hat k\ge5$ follows from \cite{KK12}.
For (ii), $\hat G$ contains neither $K_{\hat k+1}-e$ nor $K_{\hat k,\hat k}-e$
by~\cite[Proposition~6]{KK12}, and contains no $K_{\hat k}$
by~\cite[Proposition~8]{KK12}.
For (iii), a vertex outside a $(\hat k-1)$-clique with at least two neighbors in the clique violates~\cite[Proposition~12]{KK12}.
\end{proof}

By the minimality of $\hat k$, \cref{conj:main} holds for $p\in\{3, \ldots, \hat k-1\}$ colors, so the following corollary from~\cite{KK12} applies.

\begin{lemma}[Kierstead and Kostochka~{\cite[Corollary~25]{KK12}}]
\label{lem:lower-palette}
Let $3\le p<\hat k$ and let $H$ be a $p$-colorable graph with $\Delta(H)\le p$.
If $H$ has no equitable $p$-coloring, then $p$ is odd, $p$ divides $|H|$, and $H$ has a component $W\cong K_{p,p}$ such that every proper $p$-coloring of $H-V(W)$ has equal color class sizes.
\end{lemma}

In particular, under the hypotheses of \cref{lem:lower-palette}, if
$|H|=p\hat s$, then every color class of any proper $p$-coloring of
$H-V(W)$ has size $\hat s-2$, since $|W|=2p$.

\subsection{An extremal almost equitable coloring}
\label{subsec:extremal}

For a nearly equitable or almost equitable coloring $\vp$ of $\hat G$, recall the definitions of $\mc A(\vp)$ and $\ora{\mc R}(\hat G,\vp)$ from \cref{sec:setup}, and  let $A=\bigcup\mc A(\vp)$,
$B=V(\hat G)\setminus A$, $a=|\mc A(\vp)|$, and $b=\hat k-a$.

By~\cite[Proposition~15]{KK12}, $\hat G$ has a nearly equitable $\hat k$-coloring.
Choose one maximizing $a$.
Its large class $D$ is inaccessible, since a shift from $D$ to the small class would give an equitable $\hat k$-coloring, so $b\geq 1$.
If $b=1$, then $a=\hat k-1\geq 4$ by \cref{prop:structure}\textup{(i)}.
Otherwise, $b\geq 2$, so $a\geq 3$ by~\cite[Proposition~36]{KK12}.
Uncoloring one vertex of $D$ preserves all paths among the accessible classes.

An almost equitable $\hat k$-coloring of $\hat G$ is \emph{extremal} if it maximizes $a$,
then minimizes $e(\hat G[A])$, then minimizes $e(\hat G[B])$.
By the preceding paragraph, $a\ge3$ for any extremal coloring. 
Now fix any almost equitable $\hat k$-coloring $\vp$ of $\hat G$.
As in~\cite[Proposition~17]{KK12}, every vertex of $B$ sees each accessible class of $\vp$.
Indeed, a colored vertex in $B$ missing an accessible class would belong to an accessible class. If the uncolored vertex $y$ misses an accessible class $C$, then shifting witnesses along a path from $C$ to the small class and putting $y$ into the resulting small class of color $C$ would give an equitable $\hat k$-coloring of $\hat G$, a contradiction.
Thus $d_B(y)\le \hat k-a=b$ for every $y\in B$, so $\Delta(\hat G[B])\le b$.

If $y\in B$ is good, then obtain $\psi$ from $\vp$ by equitably recoloring $B-y$ with the $b$ inaccessible colors and leaving $y$ uncolored. The classes in $\mc A(\vp)$ keep their vertex sets, so the arcs between them are the same in both recoloring digraphs. Every vertex of $B$ sees each of these classes, so no other color becomes accessible in $\psi$. Thus $\psi$ has the same partition $(A,B)$ as $\vp$ and is extremal whenever $\vp$ is extremal.

For the current partition $(A,B)$, we say that $S\subseteq A$ \emph{can be made small} if there is an
equitable $a$-coloring of $\hat G[A]$ where $S$ is the small class.

\begin{lemma}\label{lem:solo-witness}
Let $\vp$ be an almost equitable $\hat k$-coloring of $\hat G$ with small class $R$.
Put $A=\bigcup\mc A(\vp)$ and $B=V(\hat G)\setminus A$.
\begin{enumerate}[label=\textup{(\roman*)}]
\item Every good or uncolored $y\in B$ sees every set that can be made small in $A$.
In particular, no solo neighbor of $y$
witnesses an arc on a  directed path to $R$.
\item If $x$ is a movable vertex of a terminal class $T$ of $\vp$, then $x$ witnesses the first arc of some  directed path from $T$ to $R$.
In particular, $T-x$ can be made small with all other classes in $A$ full, and $x$ has no good solo neighbor in $B$.
\end{enumerate}
\end{lemma}
\begin{proof}
For (i), put $a=|\mc A(\vp)|$ and $b=\hat k-a$. If $y$ is uncolored, keep the coloring of $B-y$. Otherwise $y$ is good, so equitably $b$-color $\hat G[B-y]$ with the inaccessible colors. In either case each inaccessible class is full.
Assume $y$ misses a set $S$ that can be made small.
Start with an equitable $a$-coloring of $\hat G[A]$ with $S$ as its small class, put $y$ in $S$, then combine the two colorings to get an equitable $\hat k$-coloring of $\hat G$, a contradiction.

If a solo neighbor $x\in C$ of $y$ witnesses an arc on a  directed path $\ora{P}$ to $R$, then shift along the suffix of $\ora{P}$ starting at $C$, using $x$ for the first arc.
This makes $C-x$ small, and $y$ misses $C-x$, which contradicts the previous paragraph. 

For (ii), since $x$ is movable, $x$ witnesses an arc $T\to C$ to an accessible class.
Since $T$ is terminal, there is a  directed path from $C$ to $R$ avoiding $T$.
Thus $x$ witnesses the first arc of a  directed path from $T$ to $R$.
In particular $T-x$ can be made small, so $x$ has no good solo neighbor by (i).
\end{proof}

\subsection{Exchanges at the uncolored vertex}\label{sec:clique}

In a partial coloring, suppose that an uncolored vertex $v$ has exactly
one neighbor $u$ of color $i$. An \emph{exchange} of $v$ and $u$ assigns
color $i$ to $v$ and leaves $u$ uncolored.
We give conditions under which an exchange preserves the accessible colors. 
We then use repeated exchanges to show when the accessible neighbors of the uncolored vertex form a clique.

\begin{lemma}\label{lem:3}
Let $\vp$ be an almost equitable $\hat k$-coloring of $\hat G$ maximizing
the number $a=|\mc A(\vp)|$ of accessible classes. 
Put $A=\bigcup\mc A(\vp)$ and $B=V(\hat G)\setminus A$.
Let $C\in\mc A(\vp)$ and $x\in C$, where $y\in S_x$ is uncolored or good. 
Suppose that $d_A(y)=a$ or $C$ is terminal. 
Leave $y$ uncolored, recoloring $B-y$ if necessary, and let $\psi$ be the
coloring obtained by exchanging $y$ with $x$.
\begin{enumerate}[label=\textup{(\roman*)}]
\item The accessible colors are the same in $\vp$ and $\psi$, and $y$ is adjacent to every vertex in $S_x-y$.
\item If $C$ is terminal in $\vp$, then $x$ is immovable in $\vp$
and $C-x+y$ is terminal in $\psi$.
\end{enumerate}
In particular, if $C$ is terminal and every vertex of $B$ is good,
then $S_u$ is a clique for every $u\in C$.
\end{lemma}
\begin{proof}
Let $R$ be the small class of $\vp$. Choose  directed paths from
the accessible classes to $R$, avoiding $C$ from every other class when $C$ is terminal. 
Let $W$ be the set of witnesses of arcs on these paths. 
Recoloring $B-y$ and leaving $y$ uncolored preserves these paths. 

For (i),  no vertex in $W$ is a solo neighbor of $y$ by \cref{lem:solo-witness}(i).
Since $y\in S_x$, in particular, $x\notin W$. 
Thus every vertex in $W$ remains in its original color class after the exchange. 
Moreover, every witness in $W$ for an arc not entering $C$ remains a witness for that arc.
If $C$ is terminal, then no chosen path enters $C$. 
If $d_A(y)=a$, then each accessible neighbor of $y$ is solo and hence cannot be in $W$. 
Every path therefore survives the addition of $y$ to $C-x$. 
Since $a$ is maximized, the accessible colors are preserved. 
Recall that every vertex of $B$ sees every accessible color class, so each $z\in S_x-y$ must see $C-x+y$, therefore $z$ sees $y$.

For (ii), the chosen paths from the other accessible classes to $R$ avoid $C$ and survive the exchange.
Thus $C-x+y$ is terminal in $\psi$.
By \cref{lem:solo-witness}, $x$ is immovable. 

For the last part, fix $u\in C$ and let $y,z$ be distinct vertices of $S_u$. 
Since $y$ is good and $C$ is terminal, applying (i) with $x=u$ gives $yz\in E(\hat G)$.
Hence $S_u$ is a clique.
\end{proof}

\begin{lemma}\label{lem:1}
For an almost equitable $\hat k$-coloring $\vp$ of $\hat G$, write
$A=\bigcup\mc A(\vp)$, $B=V(\hat G)\setminus A$, $a=|\mc A(\vp)|$,
and $b=\hat k-a$. Choose $\vp$ maximizing $a$ and then minimizing
$e(\hat G[A])$. Suppose $a\ge3$. Let $y\in B$ be uncolored or good, with $d_A(y)=a$.
Leave $y$ uncolored, recoloring $B-y$ if necessary.
For each $x\in N_A(y)$, let $\psi_x$ be the coloring obtained by
exchanging $y$ with $x$, and put $A_x=A-x+y$ and $B_x=B-y+x$.
\begin{enumerate}[label=\textup{(\roman*)}]
\item For every $x\in N_A(y)$, we have $e(\hat G[A_x])=e(\hat G[A])$ and
$d_{A_x}(x)=a$. If $\vp$ is extremal and $d_B(y)=b$, then $\psi_x$
is extremal and $d_{B_x}(x)=b$.

\item $\hat G[N_A(y)]$ is a component of $\hat G[A]$ isomorphic to $K_a$.
Moreover, for each $x\in N_A(y)$, $\hat G[N_A(y)-x+y]$ is a component of $\hat G[A_x]$ isomorphic to $K_a$.

\item Let $z\in B\setminus\{y\}$ be uncolored or good, with $d_A(z)=a$.
If $y$ and $z$ have a common neighbor in $A$, then $N_A(y)=N_A(z)$ and
$yz\in E(\hat G)$.
\end{enumerate}
\end{lemma}
\begin{proof}
Let $S=A+y$. 
Since $y$ sees every accessible class and $d_A(y)=a$, each $x\in N_A(y)$ is a solo neighbor of $y$.
\cref{lem:3} gives $A_x=S-x$ as
the new accessible set, and $x$ sees all $a$ accessible classes. 
Minimality of $e(\hat G[A])$ gives
$0\le e(\hat G[A_x])-e(\hat G[A])=a-d_{A_x}(x)\le0$.
If also $\vp$ is extremal and $d_B(y)=b$, then minimality gives
$0\le e(\hat G[B_x])-e(\hat G[B])=d_{B_x}(x)-b\le0$,
since $d_{\hat G}(x)\le a+b$. This proves \textup{(i)}.

For \textup{(ii)}, let $H$ be the component of $\hat G[S]$ containing $y$. 
By \textup{(i)} and \cref{lem:3}\textup{(i)}, $\psi_x$ satisfies the hypotheses of this lemma with $x$ in place of $y$.
Thus we can repeat the exchange while keeping $S$ fixed.
Performing exchanges along  paths in $H$ makes any vertex uncolored. 
Each then has exactly $a$ neighbors in $S$, one of each accessible color. 
Thus $H$ is $a$-regular.
If $H\not\cong K_{a+1}$, then \cref{thm:brooks} gives a coloring $\vp'$ of $H$ with the $a$ accessible colors, since $a\ge3$.
Among all colorings obtained by a sequence of exchanges in $H$ starting with $y$ uncolored, choose one, say $\psi'$, maximizing the number of colored vertices of $H$ whose colors agree with $\vp'$.
Since an uncolored vertex $u$ sees every accessible class and has exactly $a$ neighbors in $S-u$, it has exactly one neighbor
in each accessible class.
In particular, it has a unique neighbor $v$ with $\psi'(v)=\vp'(u)$.
Since $\vp'(v)\neq\vp'(u)$, we know $\psi'(v)\neq\vp'(v)$. 
Exchanging $v$ with $u$ increases the number of colored vertices agreeing with $\vp'$ by $1$, contradicting the choice of $\psi'$. 
Hence $H\cong K_{a+1}$, so $\hat G[N_A(y)]$ is a component of $\hat G[A]$ isomorphic to $K_a$.
The `moreover part' follows by interchanging the roles
of $x$ and $y$ and applying the first assertion to $\psi_x$.

For \textup{(iii)}, since $y$ and $z$ have a common neighbor $x\in A$, $N_A(y)=N_A(z)$ by \textup{(ii)}. 
Moreover, $y,z\in S_x$, so \cref{lem:3}\textup{(i)} gives $yz\in
E(\hat G)$.
\end{proof}

\subsection{Choosing the partition \texorpdfstring{$(\hat A,\hat B)$}{(A,B)}}\label{sec:normal}

We choose an extremal coloring for which $\hat G[B-y]$ has an equitable $b$-coloring for every $y\in B$. 


\begin{lemma}\label{lem:4}
For each extremal almost equitable $\hat k$-coloring $\vp$ of $\hat G$,
let $A=\bigcup\mc A(\vp)$, $B=V(\hat G)\setminus A$,
$a=|\mc A(\vp)|$, and $b=\hat k-a$.
Every such coloring has $b\ge1$, and there is one for which the following hold.
\begin{enumerate}[label=\textup{(\roman*)}]
\item If $b=1$, then $B$ is independent.
\item If $b=2$, then every component of $\hat G[B]$ is a path on at most
three vertices.
\item If $b\ge3$, then $\hat G[B]$ is $b$-admissible.
\end{enumerate}

Fix any extremal coloring satisfying \textup{(i)}--\textup{(iii)}.
Let $H$ be an induced subgraph of $\hat G$ with $\Delta(H)\le b$.
If every $b$-regular subgraph of $H$ lies in $B$, then $H$ has an
equitable $b$-coloring. In particular, this holds if $d_H(v)<b$
for every $v\in V(H)\setminus B$.
Moreover, every vertex of $B$ is good.
\end{lemma}
\begin{proof}
Recall that $\Delta(\hat G[B])\leq b$ (see \cref{subsec:extremal}) for an extremal coloring. 
Suppose $b\le1$. 
Let $y$ be the uncolored vertex of an extremal coloring. 
If $d_B(y)=b$, then $d_A(y)=a$, since $y$ sees all $a$
accessible classes and $d_{\hat G}(y)\le a+b$. By \cref{lem:1}\textup{(ii)},
$N_A(y)+y$ is a clique of size $a+1=\hat k-b+1\ge \hat k$, contradicting \cref{prop:structure}\textup{(ii)}. 
Thus $d_B(y)<b$, so $b\geq 1$. 
If $b=1$, then $d_B(y)=0$ and $B-y$ is a single color class.
This proves \textup{(i)}.

For \textup{(ii)}, suppose $b=2$. 
Distinct $(\hat k-1)$-cliques are disjoint. Indeed, if two $(\hat k-1)$-cliques share at least two vertices, then a vertex of one outside the other contradicts \cref{prop:structure}\textup{(iii)}.
If they share exactly one vertex, then its degree is at least $2(\hat k-2)>\hat k$, a contradiction.
Note that $\hat k\ge5$ by \cref{prop:structure}\textup{(i)}.

Let $I$ be the vertex set of one accessible class, so $I$ is independent.
We keep $I$ fixed throughout the exchanges, which will modify $A$ and $B$.  
Initially, every $(\hat k-1)$-clique $Q$ with exactly one vertex $y$ in $B$ meets $I$, since the $\hat k-2=a$ vertices of $Q-y$ belong to distinct accessible classes. 
Each exchange below replaces one vertex of $B\cap Q$ by another
vertex of $Q\setminus B$. 
This preserves the number of vertices of $B$ in $Q$ and leaves every other $(\hat k-1)$-clique untouched, since distinct $(\hat k-1)$-cliques are disjoint.  
Thus the $(\hat k-1)$-cliques with exactly one vertex in $B$ are the same throughout the exchanges, and each of them meets $I$.

Suppose there is a good vertex $y\in B\setminus I$ with $d_B(y)=2$.
Since $y$ sees all $a$ accessible classes and
$d_A(y)\le \hat k-2=a$, we have $d_A(y)=a$.
By \cref{lem:1}\textup{(ii)}, $Q_y=N_A(y)+y$ is a $(\hat k-1)$-clique whose only vertex in $B$ is $y$. 
Thus $Q_y$ meets $I$ by the previous paragraph, and since
$y\notin I$, we may choose $x\in N_A(y)\cap I$.
Since $y$ is good, we may equitably $b$-color $\hat G[B-y]$ with the $b$ inaccessible colors and leave $y$ uncolored.
We then exchange $y$ with
$x$, leaving $x$ uncolored.
Since $x$ is a solo neighbor of $y$, \cref{lem:3}\textup{(i)} shows that the accessible
colors are preserved. 
Thus the new set $B_x$ is $(B-y)+x$. 
By \cref{lem:1}\textup{(i)}, the new coloring is extremal. Since $y\notin I$ and $x\in I$, we have $|B_x\cap I|=|B\cap I|+1$.
Each exchange therefore increases $|B\cap I|$ by $1$. Hence the process ends with every good vertex $y\in B$ with $d_B(y)=2$ belonging to $I$.

Since $\Delta(\hat G[B])\le2$, every component of $\hat G[B]$ is a path or a cycle. 
Suppose $\hat G[B]$ contains an odd cycle $H_o$, which is a component, and let $z$ be the uncolored vertex. 
The two inaccessible classes give an equitable $2$-coloring of $\hat G[B-z]$. 
Thus $z$ lies on $H_o$. 
Rotating the coloring on $H_o$ makes any vertex $y$ on $H_o$ uncolored and still gives an equitable $2$-coloring of $\hat G[B-y]$. 
Thus, $y$ is good.
As $d_B(y)=2$, every vertex of $H_o$ belongs to the independent set $I$, a contradiction.

Thus $\hat G[B]$ consists of paths and even cycles. 
Every component after deleting any vertex $y\in B$ has an equitable $2$-coloring. Combining these colorings (as in
\cref{sec:minimum}) gives an equitable $2$-coloring of $\hat G[B-y]$.
Hence every vertex of $B$ is good.
If $y\in B$ satisfies $d_B(y)=2$, then it belongs to $I$. 
Since $I$ is independent, no two such vertices are
adjacent, so every component of $\hat G[B]$ is a path on at most
three vertices.

For \textup{(iii)}, suppose $b\ge3$. 
Among all extremal colorings, choose one minimizing the number $m$ of components of $\hat G[B]$ isomorphic to $K_{b+1}$ or $K_{b,b}$. 
Suppose $m>0$. 
We first claim that the uncolored vertex can be placed in one such component. 
Once it lies in such a component $H_B$, any $y\in V(H_B)$ can be left uncolored by an extremal coloring on the same partition $(A,B)$. 
If $\hat G[B]$ contains a subgraph $H_B\cong K_{b+1}$, then $H_B$ contains the uncolored vertex $z$, since $\hat G[B-z]$ has an equitable $b$-coloring. 
Since $\Delta(\hat G[B])\le b$, $H_B$ is a component of $\hat G[B]$. 
Thus for any $y\in V(H_B)\setminus\{z\}$, we may give $z$ the color of $y$ and leave $y$ uncolored; 
this is an extremal coloring with the partition $(A,B)$ where $y$ is uncolored. 

Otherwise, choose a component $H_B\cong K_{b,b}$ and fix $y\in V(H_B)$.
Let $H_0=\hat G[B\setminus V(H_B)]$ and $H_y=H_B-y$. 
Since $b\ge3$, $\Delta(H_0)\le b$, and $H_0$ contains no $(b+1)$-clique, \cref{thm:brooks} gives a proper $b$-coloring of $H_0$. 
Also, $H_y$ is bipartite and $\Delta(H_y)\leq b$. 
Since $3\le b<\hat k$ and neither $|H_0|=b(\hat s-2)+1$ nor $|H_y|=2b-1$ is divisible by $b$, \cref{lem:lower-palette} with $p=b$ gives equitable $b$-colorings $\vp_0$ and $\vp_y$ of $H_0$ and $H_y$, respectively. 
Match the color class of size $1$ of $\vp_y$ with the unique color class of size $\hat s-1$ in $\vp_0$. 
The remaining classes have size $2$ in $\vp_y$ and size $\hat s-2$ in $\vp_0$, so match them in any order.
Since there are no edges between $H_0$ and $H_y$, each matched pair of classes forms an
independent set of size $\hat s$, giving an equitable $b$-coloring of $\hat G[B-y]$. 
Thus we may leave $y$ uncolored while preserving the partition $(A,B)$, so the resulting coloring is still extremal.
This proves the first claim.

Let $J$ be the component of $\hat G$ containing $H_B$. 
We next claim that $J$ contains a component of $\hat G[A]$ not isomorphic to $K_a$.
By the padding argument in \cref{sec:minimum} and the minimality of $\hat s$, every component of $\hat G$ with at most $\hat k(\hat s-1)$ vertices has an equitable $\hat k$-coloring.
Since equitable colorings of the components can be combined, some component has more than $\hat k(\hat s-1)$ vertices, leaving fewer than $\hat k$ vertices outside it. Each vertex of $H_B$ has $b$
neighbors in $B$ and sees all $a$ accessible classes, so it has degree $a+b=\hat k$. Thus $J$ has at least $\hat k+1$ vertices and must be the component with more than $\hat k(\hat s -1)$ vertices. 

Suppose every component of $\hat G[A]$ in $J$ is isomorphic to $K_a$.
Choose a full accessible class $C$, which exists since $a\ge3$.
Each $a$-clique in $A$ contains one vertex of $C$, and every vertex of
$B$ sees $C$. Hence every vertex of $J-C$ has a neighbor in $C$.
Since fewer than $\hat k$ vertices lie outside $J$, every vertex
outside $J$ has at most $\hat k-2$ neighbors. It follows that
$\Delta(\hat G-C)\le\hat k-1$. 
Suppose some component $W$ of $\hat G-C$ is isomorphic to $K_{\hat k-1,\hat k-1}$.
Every vertex of $W$ has at least $\hat k-1$ neighbors, so $W$ lies in $J$.
Since $\Delta(\hat G[B])\le b<\hat k-1$, some vertex $v$ of $W$ lies in $A$.
The component of $\hat G[A]$ containing $v$ is an $a$-clique $Q$ with exactly one vertex in $C$.
Thus $Q\setminus C$ is an $(a-1)$-clique of $\hat G-C$ containing $v$, so it lies in $W$, which is bipartite.
Since $a\ge3$, this gives $a=3$ and $Q\setminus C=\{v,v'\}$, where $v$ and $v'$ lie in different parts of $W$.
Every other vertex of $W$ is adjacent to $v$ or $v'$, so it lies in $B$, because $Q$ is a component of $\hat G[A]$.
Hence $\hat G[B]$ contains $K_{\hat k-2,\hat k-2}$, which is impossible since $\Delta(\hat G[B])\le b=\hat k-3$.

By \cref{prop:structure}\textup{(ii)}, $\hat G-C$ contains no $K_{\hat k}$, so $\hat G-C$ is
$(\hat k-1)$-admissible.
By the minimality of $\hat k$, $\hat G-C$ has an equitable $(\hat k-1)$-coloring. Since $|C|=\hat s$, each class has
size $\hat s$, and adding $C$ gives an equitable $\hat k$-coloring
of $\hat G$, a contradiction. This proves the second claim.

Among all extremal colorings attaining $m$, choose a component $H_B$
of $\hat G[B]$ isomorphic to $K_{b+1}$ or $K_{b,b}$ containing the uncolored vertex and a component $H$ of $\hat G[A]$ not isomorphic to $K_a$ in the same component of $\hat G$ as $H_B$, minimizing the distance from $H_B$ to $H$. Such a pair exists by the two claims.
Take a shortest path from $H_B$ to $H$,
and let $yx$ be its first edge, with $y\in V(H_B)$. Then $x\in A$,
since the path leaves a component $H_B$ of $\hat G[B]$.
By the first claim above, we may leave $y$ uncolored.

Since $d_B(y)=b$ and $y$ sees all $a$ accessible classes, we have $a\le d_A(y)\le \hat k-b=a$. Exchange $y$ with $x$. 
By \cref{lem:3}\textup{(i)}, the accessible colors are preserved, so the
new set $B_x$ is $(B-y)+x$. By \cref{lem:1}\textup{(i)}, the new
coloring is extremal.

Since $H_B-y$ has no $b$-regular component, $\hat G[B-y]$ has exactly $m-1$ components isomorphic to $K_{b+1}$ or $K_{b,b}$. 
Adding $x$ to $B-y$ creates at most one such component, and any new component must contain $x$. 
By minimality of $m$, $\hat G[B_x]$ has exactly $m$ such components, one of which contains $x$. Denote it by $H'_B$.

By \cref{lem:1}\textup{(ii)}, the exchange replaces $x$ by $y$ in
the $K_a$ component on $N_A(y)$ and preserves every other component
of $\hat G[A]$. Since $H$ is not isomorphic to $K_a$, it remains a
component on the same vertex set. Now $H'_B$ contains the uncolored vertex $x$, which is closer to $H$ than $y$. 
Thus $H'_B$ is closer to $H$ than $H_B$ was, contradicting the choice of $H_B$ and $H$. 
Hence $m=0$, proving \textup{(iii)}.

Finally, let $H$ be an induced subgraph of $\hat G$ with $\Delta(H)\le b$,
and suppose every $b$-regular subgraph of $H$ lies in $B$.
For $b\ge3$, $H$ is $b$-admissible by \textup{(iii)}, so minimality of $\hat k$ gives an equitable $b$-coloring.
For $b=2$, $H$ is a union of paths as a cycle would have to be in $\hat G[B]$, contradicting \textup{(ii)}.
Thus $H$ is equitably $2$-colorable. 
For $b=1$, $H$ has no edges, as an edge would have to be in the independent set $B$, a contradiction. 
Thus $H$ is equitably $1$-colorable. 
Taking $H=\hat G[B-y]$ shows that every $y\in B$ is good.
\end{proof}

Choose an extremal coloring given by \cref{lem:4} and fix its partition $(\hat A,\hat B)$ for the rest of the proof. 
Let $\hat a$ and $\hat b$ be its numbers of accessible and inaccessible classes,  respectively. 
These numbers are the same for every extremal coloring, since each maximizes the number of accessible classes.
Every induced subgraph of $\hat G[\hat B]$ is equitably $\hat b$-colorable
by \cref{lem:4}.


\section{Tree exchanges and degree bounds}\label{sec:incidence}

We work on the fixed partition $(\hat A,\hat B)$ of $\hat G$ from \cref{lem:4}.
When $\hat b\ge2$, we show that every terminal class of an almost equitable
coloring on $(\hat A, \hat B)$ contains a movable vertex with at least $2\hat b+1$
neighbors in $\hat B$. Kierstead and Kostochka proved this bound for $\hat s\le4$ in~\cite[Corollary~25]{KK15}.
We obtain the bound for all
$\hat s$ by counting edges from movable vertices to the tree components of a
bipartite graph between a subset of the class and $\hat B$.

\subsection{Exchanges on a tree}

The proof of~\cite[Lemma~18]{KK12} uses two nonadjacent solo neighbors
to replace one vertex of the small class. We use this exchange on a tree.
The first vertex removed from the small class has two replacements,
and each further vertex removed has one. The first lemma describes the neighborhoods in $\hat B$ that we
will use to choose these replacements.

\begin{lemma}
\label{lem:class-neighbors}
Let $\vp$ be an almost equitable coloring on $(\hat A,\hat B)$.
\begin{enumerate}[label=\textup{(\roman*)}]
\item For every $y\in\hat B$ and $C\in\mc A(\vp)$, we have $d_{\hat B}(y)+d_C(y)\le\hat b+1$.
Moreover, if $d_{\hat B}(y)=\hat b$, then $N_{\hat A}(y)$ is an $\hat a$-clique, so $y$ has at most one neighbor in any independent subset of $\hat A$.
\item Suppose $\hat b\ge2$ and let $u\in \hat A$ and $R=\{y\in N_{\hat B}(u):d_{\hat B}(y)=\hat b\}$.
Then $R$ forms a clique of size at most $\hat b-1$. 
Moreover, in each $\hat b$-clique $Q$ in $N_{\hat B}(u)$, at least two vertices $q$ satisfy $N_{\hat B}(q)\subseteq Q$. 
Consequently any $\hat b+1$ vertices of $N_{\hat B}(u)$ contain at most one $\hat b$-clique.
\end{enumerate}
\end{lemma}
\begin{proof}
The fixed partition $(\hat A, \hat B)$ comes from an extremal coloring, so $\vp$ has the same values of $\hat a$, $e(\hat G[\hat A])$, and $e(\hat G[\hat B])$ and is extremal as well.
Note that if $d_{\hat B}(y)=\hat b$, then $\hat a\le d_{\hat A}(y)\le \hat k-\hat b=\hat a$. 

For \textup{(i)}, $y$ sees each of the $\hat a-1$ accessible classes other
than $C$, so $d_{\hat B}(y)+d_C(y)\le \hat k-(\hat a-1)=\hat b+1$. If $d_{\hat B}(y)=\hat b$, then $d_{\hat A}(y)=\hat a$, and $y$ is good by \cref{lem:4}. Thus \cref{lem:1}\textup{(ii)} gives that $N_{\hat A}(y)$ is an $\hat a$-clique. 

For \textup{(ii)}, all vertices in $R$ have a common neighbor $u$. 
By \cref{lem:1}\textup{(iii)}, any two distinct vertices of $R$ are adjacent and have the same neighborhood in $\hat A$.
Suppose a $\hat b$-clique $Q$ in $N_{\hat B}(u)$ contains at least $\hat b-1$ vertices of $R$.
Choose $y\in Q\cap R$ and put $Q'=N_{\hat A}(y)$, an $\hat a$-clique by \textup{(i)}.
Together with any $\hat b-1$ vertices of $Q\cap R$, $Q'$ forms a $(\hat k-1)$-clique $Q''$.
The remaining vertex of $Q$ sees both $u\in Q'$ and a vertex of $Q''\cap Q$, contradicting \cref{prop:structure}\textup{(iii)}.
Thus $Q$ has at least two vertices $q$ where $N_{\hat B}(q)\subseteq Q$. 
In particular, $R$ cannot contain a $\hat b$-clique, so $|R|\le \hat b-1$.
Two distinct $\hat b$-cliques $Q_1, Q_2\subseteq N_{\hat B}(u)$ on $\hat b+1$ vertices satisfy $|Q_1\cap Q_2|=\hat b-1$, and $Q_1\cap Q_2\subseteq R$, so $|Q_1\cap R|\geq \hat b-1$, a contradiction. 
\end{proof}

For $U\subseteq C\subseteq\hat A$ and a tree component $T$ of
$\hat G[U,\hat B]$, write
$T_B(C\setminus U)=\{y\in\hat B\cap V(T):y\text{ sees }C\setminus U\}$.

\begin{lemma}
\label{lem:rooted-tree-exchange}
Suppose $\hat b\ge2$. Let $U\subseteq\hat A$ be independent, and let $T$
be a tree component of $\hat G[U,\hat B]$ in which every vertex of
$U\cap V(T)$ has degree $\hat b+1$.
Let $C\supseteq U$ be the small class in an equitable $\hat a$-coloring of $\hat G[\hat A]$.
Root $T$ at $y\in \hat B\cap V(T)$ with $d_{\hat B}(y)<\hat b$. If $T_B(C\setminus U)\subseteq\{y\}$, then
the children of each vertex of $U\cap V(T)$ form a clique in $\hat G[\hat B]$.
\end{lemma}
\begin{proof}
Suppose otherwise.
Among the vertices of $U\cap V(T)$ whose children do not form a clique, choose $u$ farthest from $y$ in $T$.
If possible, then choose two nonadjacent children $p, q$ of $u$ with $d_{\hat B}(p)=\hat b$, so every other child of $u$ with $\hat b$ neighbors in $\hat B$ is adjacent to $p$ by \cref{lem:class-neighbors}\textup{(ii)}. 
Otherwise, choose any two nonadjacent children $p,q$ of $u$, so every child of $u$ with $\hat b$ neighbors in $\hat B$ is adjacent to all its siblings, including $p$.

We modify $C$. 
Whenever a vertex enters $C$, its neighbors in $U$ must leave $C$ as well. 
Let $U^-$ and $U^+$ be the sets of vertices removed from and added to, respectively, $U$. 
Start with $u\in U^-$ and $p,q\in U^+$. 
For each vertex put in $U^+$, put all its children in $U^-$. 
For each vertex $v$ thus added to $U^-$, the $\hat b$ children of $v$ form a clique, since $v$ is farther away from $y$ than $u$. 
By \cref{lem:class-neighbors}\textup{(ii)}, at least two of these children have no neighbors in $\hat B$ outside this clique. Choose one such child $p_v$ and put it in $U^+$. 
Continue down the tree. 
The vertices in $U^-\cup U^+$ form a connected subtree of $T$, and $|U^+|=|U^-|+1$ since every vertex of $U^-$ contributes $1$ except $u$ who contributes $2$.

Each vertex of $U^+$ misses $C\setminus U$ since it is distinct from $y$ and $T_B(C\setminus U)\subseteq\{y\}$.
Its neighbors in $U$ are its parent and its children, all in $U^-$.
Also, $U^+$ is independent since
$p,q$ are nonadjacent, and the only neighbors of each $p_v$ in $\hat B$ are its siblings, none of which was chosen.
Thus $(C\setminus U^-)\cup U^+$ is independent
and full.

It remains to equitably $\hat b$-color $H=\hat G[(\hat B\setminus U^+)\cup U^-]$. 
Every vertex of $U^-$ loses its parent and its chosen child, except for $u$ who loses $p,q$.
Thus, every vertex of $U^-$ loses at least two of its $\hat b+1$ neighbors in $\hat B$. 
Since $U^-$ is independent,  every vertex $v\in U^-$ satisfies $d_H(v)<\hat b$. 

A vertex $z\in \hat B\setminus U^+$ has at most one neighbor in $U^-$ since if $z$ had two neighbors in $U^-$, they would give a cycle in $T$, which is a tree. 
It remains to consider $z$ with  $d_{\hat B}(z)=\hat b$  adjacent to $v\in U^-$.
Note that $z\neq y$ since $d_{\hat B}(y)<\hat b$. 
By \cref{lem:class-neighbors}\textup{(i)}, $v$ is the only neighbor of $z$ in $U$. 
Thus $z$ is a leaf of $T$, so $z$ is a child of $v$. 
If $v\ne u$, then the children of $v$ form a clique, so $z$ is adjacent to $p_v\in U^+$. 
Otherwise, $v=u$, so $z$ is adjacent to $p\in U^+$.
In either case, $z$ gains a neighbor $v\in U^-$ and loses at least one neighbor in $U^+$, so $d_H(z)\le \hat b$.

Now $\Delta(H)\le \hat b$ and $d_H(v)<\hat b$ for each $v\in V(H)\setminus \hat B$.
By \cref{lem:4}, $H$ has an equitable $\hat b$-coloring. Since
$|H|=|\hat B|-1=\hat b\hat s$, its classes are full.
Together with the $\hat a$ full
classes already constructed, this gives an equitable
$\hat k$-coloring of $\hat G$, a contradiction.
\end{proof}

\begin{corollary}\label{lem:tree}
Suppose $\hat b\ge2$. Let $U\subseteq\hat A$ be independent, and let $T$
be a tree component of $\hat G[U,\hat B]$ in which every vertex of
$U\cap V(T)$ has degree $\hat b+1$.
For a small class $C\supseteq U$ in an equitable $\hat a$-coloring of $\hat G[\hat A]$, $T_B(C\setminus U)$ is nonempty.
Moreover, if $C$ and $C'$ are two such small classes in possibly different colorings and $|T_B(C\setminus U)|=|T_B(C'\setminus U)|=1$, then
$T_B(C\setminus U)=T_B(C'\setminus U)$.
\end{corollary}
\begin{proof}
If $T$ consists of a single vertex $y$, then $y\in \hat B$ and $y$ misses $U$. 
If $y$ misses also $C\setminus U$, then put $y$ into $C$ and equitably $\hat b$-color $\hat G[\hat B-y]$ by \cref{lem:4}, giving an equitable $\hat k$-coloring of $\hat G$, a contradiction.
Thus $T_B(C\setminus U)=\{y\}$ for every such $C$.

Suppose $T$ is nontrivial. We claim that there is at most one choice of root in $\hat B\cap V(T)$ for which the children of every vertex of $U\cap V(T)$ form a clique in $\hat G[\hat B]$. 
Suppose two distinct roots $r_1, r_2$ had this property, and choose a vertex $u\in U$ on the $r_1, r_2$-path on $T$. 
Depending on the root, $u$ has different parents, so the children of $u$ are distinct $\hat b$-cliques among its $\hat b+1$ neighbors,
contradicting \cref{lem:class-neighbors}\textup{(ii)}.

If $T_B(C\setminus U)$ were empty, then take any $u\in U\cap V(T)$. 
Of the $\hat b+1$ neighbors of $u$, at most $\hat b-1$ have $\hat b$ neighbors in $\hat B$ by \cref{lem:class-neighbors}\textup{(ii)}. 
Since $\Delta(\hat G[\hat B])\le \hat b$, $u$ has two distinct neighbors $y_1,y_2$ with less than $\hat b$ neighbors in $\hat B$. 
For each $i\in\{1,2\}$, we have $T_B(C\setminus U)=\emptyset\subseteq\{y_i\}$. 
Thus, by \cref{lem:rooted-tree-exchange}, rooting $T$ at either $y_1$ or $y_2$ makes the children of every vertex of $U\cap V(T)$ a clique in $\hat G[\hat B]$. 
This contradicts the previous paragraph, hence $T_B(C\setminus U)$ is nonempty.

Now suppose, $T_B(C\setminus U)=\{y\}$, so $y$ sees $C\setminus U$. 
Since $T$ is nontrivial, $y$ has another neighbor in $U$.
Thus $y$ has two neighbors in the independent set $C$, so \cref{lem:class-neighbors}\textup{(i)} implies $d_{\hat B}(y)<\hat b$. 
By \cref{lem:rooted-tree-exchange}, rooting $T$ at $y$ implies that the children of each vertex of $U\cap V(T)$ form a clique in $\hat G[\hat B]$. 
By the claim, there is at most one such root, so $T_B(C'\setminus U)=\{y\}$ for every such $C'$ with
$|T_B(C'\setminus U)|=1$.
\end{proof}

\subsection{Degree bounds for terminal classes}

Suppose $\hat b\ge2$ and $U$ lies in a small class $C$.
For every tree component $T$ of $\hat G[U,\hat B]$ in which each vertex
of $U\cap V(T)$ has degree $\hat b+1$, \cref{lem:tree} gives an edge
from $C\setminus U$ to $V(T)\cap\hat B$.
We count these edges, then apply the bound to the movable vertices of a terminal class.

\begin{lemma}\label{lem:tree-count}
Suppose $\hat b\ge2$. Let $I=U\cup R$ be an independent set in $\hat A$, with $U,R$ disjoint.
Suppose $d_{\hat B}(u)\le \hat b+1$ for $u\in U$, and $d_{\hat B}(v)\le2\hat b$ for $v\in R$.
Put $h=\hat s-|I|\ge1$, and let $W\subseteq \hat A\setminus I$ have size
$h+q$, where $q\ge0$. Suppose $(I\cup Y)-x$ can be made small for
every $h$-subset $Y$ of $W$ and every $x\in R\cup Y$. Then
\begin{equation}\label{eq:pool-incidences}
   \sum_{x\in W}d_{\hat B}(x)\ge (q+2)(\hat b h+1).
\end{equation}
If $h\ge2$, $q\ge1$, and $d_{\hat B}(x)\le2\hat b+1$ for $x\in W$, then $h=2$ and all vertices of $W$ have the same $2\hat b+1$ neighbors in $\hat B$.
\end{lemma}
\begin{proof}
For a component $H$ of $\hat G[U,\hat B]$, we have
$|H|-1\le e(H)\le(\hat b+1)|U\cap V(H)|$, so
$|\hat B\cap V(H)|-\hat b|U\cap V(H)|\le1$.
Equality holds precisely when $H$ is a tree and every vertex of
$U\cap V(H)$ has degree $\hat b+1$. This includes isolated vertices
of $\hat B$. Let $t_i$ count these trees having exactly $i$ edges
from $R$ to their vertices in $\hat B$.

For every component $H$ not counted by any $t_i$, the integer $|\hat B\cap V(H)|-\hat b|U\cap V(H)|$ is strictly less than $1$
by the equality condition above, so it is at most $0$.
Thus, summing over all components of $\hat G[U,\hat B]$ gives
$\sum_i t_i\ge\sum_H\bigl(|\hat B\cap V(H)|-\hat b|U\cap V(H)|\bigr)
=|\hat B|-\hat b|U|=\hat b h+1+\hat b|R|$,
where the last equality holds since $|\hat B|=\hat b\hat s+1$ and
$|U|=\hat s-h-|R|$.
Moreover, since these trees are pairwise vertex-disjoint,
$\sum_i it_i\le\sum_{v\in R}d_{\hat B}(v)\le2\hat b|R|$.
Combining these two inequalities gives
$2t_0+t_1
\ge\sum_i(2-i)t_i
=2\sum_i t_i-\sum_i it_i
\ge2(\hat b h+1+\hat b|R|)-2\hat b|R|
=2\hat b h+2$.

For every such tree $T$ and every $h$-subset $Y$ of $W$,
at least two vertices of $R\cup Y$ see $\hat B\cap V(T)$.
Otherwise, let $x$ be the unique vertex of $R\cup Y$ that
sees $\hat B\cap V(T)$, if such a vertex exists, and any vertex of $Y$ otherwise.
By hypothesis, $(I\cup Y)-x$ can be made small.
However, no vertex of $(R\cup Y)-x$ sees $\hat B\cap V(T)$,
contradicting \cref{lem:tree} with $C=(I\cup Y)-x$.

For a tree counted by $t_i$ with $i\le1$, at most $i$ vertices of $R$ see $\hat B\cap V(T)$.
Thus at least $2-i$ vertices of every $h$-subset of $W$ see $\hat B\cap V(T)$.
Since $|W|=h+q$, at least $q+2-i$ vertices of $W$ see $\hat B\cap V(T)$.
Counting edges from $W$ to $\hat B\cap V(T)$ gives
$\sum_{x\in W}d_{\hat B}(x)
\ge(q+2)t_0+(q+1)t_1
=\frac{q+2}{2}(2t_0+t_1)+\frac{q}{2}t_1
\ge(q+2)(\hat b h+1)+\frac{q}{2}t_1$.
In particular, \eqref{eq:pool-incidences} holds.

Under the last hypotheses, we also have $\sum_{x\in W}d_{\hat B}(x)\le(2\hat b+1)(h+q)$.
Combining the two bounds gives
$0\ge(q+2)(\hat b h+1)+\frac{q}{2}t_1-(2\hat b+1)(h+q)
=(h-2)(\hat b q-1)+\frac{q}{2}t_1$.
Since $\hat b\ge2$, $h\ge2$, and $q\ge1$, we have $h=2$
and $t_1=0$. Hence $t_0\ge2\hat b+1$.

Since $|W|=q+2$, every vertex of $W$ sees every tree
counted by $t_0$.
As $d_{\hat B}(x)\le2\hat b+1$ for every $x\in W$, we have $t_0=2\hat b+1$, and each vertex of $W$ has exactly one neighbor in each of these trees and no other neighbors in $\hat B$.

Fix a tree $T$ counted by $t_0$.
Since $h=2$, the hypothesis implies that $I+x$ can be made small for every $x\in W$.
Since $(I+x)\setminus U=R+x$ and $R$ misses $\hat B\cap V(T)$, the unique neighbor of
$x$ in $\hat B\cap V(T)$ is the unique member of $T_B(R+x)$.
By \cref{lem:tree}, this neighbor is common to all vertices of $W$.
Therefore, all vertices of $W$ have the same $2\hat b+1$
neighbors in $\hat B$.
\end{proof}

\begin{lemma}\label{lem:5}
Let $\vp$ be an almost equitable coloring on $(\hat A,\hat B)$ with $\hat b\ge2$.
Let $M$ be the set of movable vertices of a terminal class $T\in\mc A(\vp)$.
\begin{enumerate}[label=\textup{(\roman*)}]
\item $\sum_{x\in M}(d_{\hat B}(x)-2\hat b)\ge2$.

\item We have $\hat a>\hat b$, and some vertex $v\in M$ satisfies $d_{\hat B}(v)\geq 2\hat b+1$ and misses at least $\hat b$ accessible classes other than $T$.

\item Let $T\in\mc S\subseteq\mc A(\vp)$.
If exactly $q$ accessible classes outside $\mc S$ receive an arc from a class of $\mc S$, then $|\mc S|+q\ge\hat b+1$.
\end{enumerate}
\end{lemma}
\begin{proof}
For \textup{(i)}, since $T$ is full and accessible, the first arc of a path from $T$ to the small class has a witness in $M$, so $M\ne\emptyset$.
Take $I=U=T\setminus M$, $R=\emptyset$, $W=M$, and $q=0$ in
\cref{lem:tree-count}.
Since $T$ is full,
$h=\hat s-|I|=|M|$, so $M$ is the only $h$-subset of $W$.
Each $u\in U$ is immovable, so $u$ sees all $\hat a-1$ other accessible classes, implying $d_{\hat B}(u)\le\hat k-(\hat a-1)=\hat b+1$. For each $x\in M$, the set
$(I\cup M)-x=T-x$ can be made small by
\cref{lem:solo-witness}\textup{(ii)}.
Hence \eqref{eq:pool-incidences} gives $\sum_{x\in M}(d_{\hat B}(x)-2\hat b-1)\ge2-|M|$.
Adding $|M|$ to both sides gives $\sum_{x\in M}(d_{\hat B}(x)-2\hat b)\ge2$.

For \textup{(ii)}, by \textup{(i)} some $v\in M$ satisfies
$d_{\hat B}(v)\ge2\hat b+1$. Since $0\le d_{\hat A}(v)\le\hat k-(2\hat b+1)=\hat a-\hat b-1$, we have
$\hat a>\hat b$. Of the $\hat a-1$ accessible classes other than $T$, at most
$\hat a-\hat b-1$ contain a neighbor of $v$, so $v$ misses at least $\hat b$ accessible classes other than $T$.

For \textup{(iii)}, let $v$ be the vertex given by \textup{(ii)}, so $v$ misses at least $\hat b$ accessible classes other than $T$.
Also, $v$ misses at most $|\mc S|-1$ classes in $\mc S\setminus\{T\}$ and misses at most $q$ accessible classes outside $\mc S$.
Hence $\hat b\le|\mc S|-1+q$, as desired.
\end{proof}


\section{Recoloring accessible classes}\label{sec:closed}

By definition, every accessible class can reach the small class.
We show when the small class can also reach every accessible class,
and when moving a vertex into the small class preserves the accessible
colors and the partition $(A,B)$. Both arguments use a recoloring
that would give an equitable coloring of $\hat G$.

\subsection{Recoloring with an uncolored complete bipartite graph}

We first give a general recoloring lemma and then apply it in \cref{lem:8}, where one part of the uncolored complete bipartite graph consists of vertices from accessible classes.

For odd $p\geq 3$, let $W\cong K_{p,p}$, and suppose there
are $p$ tiny classes, with all other classes full and the vertices of $W$ uncolored.
Since both parts of $W$ have odd size, we cannot simply fill the tiny classes with pairs of vertices from the same part of $W$.
We use two ways to overcome this parity obstruction.

\begin{enumerate}[label=\textup{(A\arabic*)}]
\item\label{Kst-onethree}
Suppose a proper recoloring has $p-2$ tiny classes, one class of size $s-3$, one small class, and all other classes full, with $V(W)$ uncolored.
If all classes that are not full miss $W$, then add three vertices from one part of $W$ to the class of size $s-3$ and one
vertex from the other part to the small class.

\item\label{Kst-oneone}
Suppose a proper  recoloring assigns $y\in V(W)$ to a color class so that there are $p-1$ tiny classes, one small class, every other class full.
If a vertex $z$ from the part of $W$ not containing $y$
misses the small class, then add $z$ to the small class.
\end{enumerate}

In either case, an even number of uncolored vertices remains in each part of $W$.
If the remaining tiny classes miss the uncolored vertices of $W$, then we can fill each tiny class with two vertices from the same part of $W$.

\begin{lemma}\label{lem:9}
Let $p\geq 3$ be odd and let $r\geq 1$.
Suppose $V(H)$ can be partitioned into $p$ tiny classes, $r$ full classes, and the vertex set of an induced subgraph $W\cong K_{p,p}$. Suppose at most one vertex of $W$ sees the union of the tiny classes.
Fix a tiny class $C^{t_0}$.
For each full class $C^f$, fix a vertex $w(C^f)\in C^f$.
For each $C^f$, choose a target class $t(C^f)\notin\{C^f,C^{t_0}\}$
such that the following hold:
\begin{itemize}
\item If $t(C^f)$ is full, then $w(C^f)$ misses $t(C^f)-w(t(C^f))$.
\item If $t(C^f)$ is tiny, then $w(C^f)$ misses $t(C^f)$ and has
a nonneighbor in each part of $W$.
\end{itemize}
Let $\ora{\mc D}$ be the digraph whose vertices are the
color classes and arcs are $C^f\to t(C^f)$ for each full class $C^f$.
Suppose every full class $C^f$ has a directed path $\ora{P}^f$ to a tiny class in $\ora{\mc D}$.
If every vertex outside the tiny classes and every
vertex of $C^{t_0}$ has degree at most $p+r$ in $H$,
then $H$ has an equitable $(p+r)$-coloring.
\end{lemma}
\begin{proof}
In $\ora{\mc D}$, every full class has outdegree $1$ and can reach a tiny class, so $\ora{\mc D}$ is acyclic.
Choose a full class $C^{f_0}$ with indegree $0$ in $\ora{\mc D}$.
For any full class $C^f$, moving the chosen vertices along
$\ora{P}^f$, starting at the end of the path results in a proper coloring since for each $C^f$, $w(C^f)$ misses $t(C^f)$ after $w(t(C^f))$, if any, has left.
After these moves, $C^f-w(C^f)$ and the enlarged tiny class are small, and all other classes keep their sizes.
Moreover, $C^{f_0}$ is unchanged unless $C^f=C^{f_0}$.

Suppose $H$ has no equitable $(p+r)$-coloring.
Let $y\in V(W)$ such that $V(W)-y$ misses the tiny classes.
If $y$ misses $C^f-w(C^f)$ for some full class $C^f$, then shift along $\ora{P}^f$ and move $y$ into $C^f-w(C^f)$.
Since the vertex added to the tiny class has a nonneighbor in each part of $W$, \ref{Kst-oneone} gives a contradiction.
Thus, $y$ sees $C^f-w(C^f)$ for every full class $C^f$.
Since $p+r=d_W(y)+r\le d_H(y)\le p+r$, $y$ has exactly one neighbor in each full class $C^f$, which belongs to $C^f-w(C^f)$ $(\ast^1)$, and misses all tiny classes.
Applying the above argument to the possible vertex of $W$ seeing a tiny class implies that $W$ misses all tiny classes $(\ast^2)$.
Hence $(\ast^1)$ holds for every vertex of $W$, so $w(C^f)$ misses $W$ for every full class $C^f$.

Let $x\in C^{t_0}$, and suppose  $x$ misses a class $C\ne C^{t_0}$.
If $C$ is a full class $C^f$, then shift along $\ora{P}^f$ and move $x$ into $C-w(C)$.
If $C$ is tiny, then move $x$ into $C$.
In either case, $C^{t_0}-x$ has size $s-3$, one other class has size $s-1$, and all other classes retain their sizes.
By $(\ast^1)$ and $(\ast^2)$,  all classes that are not full miss $W$, so \ref{Kst-onethree} gives a contradiction. 
Thus, every vertex of $C^{t_0}$ sees every other class. 

Let $M$ consist of the vertices $v\in C^{f_0}$ for which a proper recoloring of $H-V(W)$ has $C^{f_0}-v$ as a small class,
adds a vertex missing $W$ to one tiny class other than $C^{t_0}$,
keeps the other originally full classes full, and leaves the other tiny classes unchanged.
By $(\ast^1)$, shifting along $\ora{P}^{f_0}$ shows that $w(C^{f_0})\in M$.
Every $v\in M$ misses $W$ $(\ast^3)$, since otherwise a neighbor $y\in V(W)$ of $v$ misses $C^{f_0}-v$ by $(\ast^1)$.
In the recoloring guaranteed by the definition of $M$, the enlarged tiny class misses $W$ by $(\ast^2)$ and the definition of $M$, so adding $y$ to $C^{f_0}-v$ allows us to apply \ref{Kst-oneone}, a contradiction.

Let $v\in C^{f_0}-M$. 
If $v$ misses another full class $C^f$, then shifting along $\ora{P}^f$ and moving $v$ into $C^f-w(C^f)$ shows that $v\in M$, a contradiction. 
So $v$ sees all other $r-1$ full classes, thus, $d_W(v)\leq d_H(v)-(r-1)\leq p+1<2p$. 
Hence, if $v$ sees $W$, then there is an edge $yz\in E(W)$ such that $v$ sees $y$ but misses $z$. 
Suppose $v$ misses a tiny class $C\ne C^{t_0}$, and move $v$ into $C$. 
If $v$ misses $W$, then $v\in M$, a contradiction. 
Otherwise, by $(\ast^1)$ and $(\ast^2)$, $y$ misses $C^{f_0}-v$ and $z$ misses $C+v$.
Thus, adding $y$ to $C^{f_0}-v$ allows us to apply \ref{Kst-oneone}, a contradiction.
Thus, $v$ sees every class except $C^{f_0}$ and $C^{t_0}$.

Put any $y\in V(W)$ in $C^{t_0}$, and let $P$ be the component of $H[C^{f_0}-M,C^{t_0}+y]$ containing $y$. 
Since $y$ has exactly one neighbor in $C^{f_0}$ by $(\ast^1)$ and misses $M$ by $(\ast^3)$, we have $d_P(y)=1$.
Since every vertex of $(C^{f_0}-M)\cup C^{t_0}$ sees the other
$p+r-2$ classes, we have $d_{C^{f_0}}(v)+d_{C^{t_0}}(v)+d_W(v)\le (p+r)-(p+r-2)=2$ for $v\in (C^{f_0}-M)\cup C^{t_0}$.
Hence $P$ is a path.
Let $y'$ be the endpoint of $P$ other than $y$. 
Every internal vertex of $P$ misses $M\cup (V(W)-y)$ since it already has two neighbors on $P$, and $y$ misses $M$  by $(\ast^3)$. 
Thus, among the vertices of $P$ only $y'$ can see $M$, and only if $y'\in C^{t_0}$, and $y'$ has at most one neighbor in $M$ $(\ast^4)$.

If $y'\in C^{f_0}$, then by $(\ast^4)$, no vertex of $P$ sees $M$, so $P$ is also a component of $H[C^{f_0},C^{t_0}+y]$.
Move each vertex of $P$ to the other color class, so the new classes corresponding to $C^{f_0}$ and $C^{t_0}$ are  full and small, respectively.
In the new small class, only $y'$ can see $V(W)-y$, and $y'$ cannot have two neighbors in $V(W)-y$.
Note that $W$ misses all tiny classes by $(\ast^2)$. 
Thus \ref{Kst-oneone} applies, a contradiction. 

If $y'\in C^{t_0}$, then by $(\ast^4)$ we can choose $v\in  M$ such that no vertex of $P$ sees $M-v$. 
Take the recoloring guaranteed by the definition of $M$
and move $y$ into $C^{t_0}$.
Now $P$ is a component of $H[C^{f_0}-v,C^{t_0}+y]$.
Move each vertex of $P$ to the other color class, so  the new classes corresponding to $C^{f_0}$ and $C^{t_0}$ are full and tiny, respectively.
By $(\ast^2)$ and since every internal vertex of $P$ misses $V(W)-y$, the new tiny class misses $V(W)-y$.
The small class misses $W$ by $(\ast^2)$ and the definition
of $M$, so \ref{Kst-oneone} applies, a contradiction.
\end{proof}

\begin{corollary}\label{lem:8}
Let $\vp$ be an almost equitable $\hat k$-coloring of $\hat G$ with small class $R$ and $b\ge1$ inaccessible classes.
Let $B=V(\hat G)\setminus\bigcup\mc A(\vp)$.
Let $C_0,\ldots,C_b$ be distinct accessible classes, with $C_1,\ldots,C_b$ full.
Suppose $C_0=R$ or $C_0$ has an arc to $R$.
Suppose $(X, S, U)$ is a partition of $C_0\cup\cdots\cup C_b\cup B$ where $X$ is an independent set consisting of one vertex from $C_0$ and two vertices from each of $C_1, \ldots, C_b$ and $S\subseteq B$ such that $\hat G[X,S]\cong K_{2b+1,2b+1}$.
If $\hat G[B-S]$ has an equitable $b$-coloring and at most one vertex of $X$ sees $U$, then $\hat G$ has an equitable $\hat k$-coloring.
\end{corollary}
\begin{proof}
Let $a=\hat k-b$ be the number of accessible classes. Put $p=2b+1$ and $r=a-b-1$. Each $y\in S$ sees every vertex of $X$ and all $r$ other accessible classes, so it has no neighbors elsewhere. 
Thus $W=\hat G[X\cup S]\cong K_{p,p}$, $S$ misses $U$, and $S\subseteq\SN(C)$ for every accessible class $C$ outside $C_1,\ldots,C_b$. 
For every $y\in S$, adding $S-y$ in pairs to the color classes of an equitable $b$-coloring of $\hat G[B-S]$ shows that $y$ is good.
Since \cref{prop:structure}\textup{(ii)} excludes $K_{\hat k,\hat k}$, we have $r\ge1$.

For each full accessible class $C$ outside $C_0,\ldots,C_b$, choose the first arc $C\to t(C)$ of a shortest path to $R$ and a witness for it. 
If $C_0\ne R$, then also choose a witness $w$ for the arc $C_0\to R$. Each chosen witness misses $S$ by \cref{lem:solo-witness}\textup{(i)}, so it lies outside $X$.
If $C_0\ne R$, then move $w$ into $R$. Now the class of color $C_0$ is small.
Remove $X$ and color $\hat G[B-S]$ equitably, leaving $W$ uncolored. 
The $b+1$ classes of colors $C_0,\ldots,C_b$ and the $b$ classes of $B-S$ are tiny and lie in $U$. 
All other classes are full.

If $R\ne C_0$, then take $t(R)=C_0$ with witness $w$. 
Each shortest-path arc decreases the distance to the original $R$, so following the chosen arcs from any full class leads to a tiny class whose color is one of $C_0,\ldots,C_b$.
Each witness misses both original endpoint classes. The only target that may have gained a vertex is $R$, and that vertex is its chosen witness $w$. 
A witness with target $C_i$ therefore misses the vertices of $X$ originally in $C_i$. 
Each chosen witness also misses $S$, otherwise it is a solo neighbor of some good vertex $y\in S$, contradicting \cref{lem:solo-witness}\textup{(i)}.
Thus every witness with a tiny target has a nonneighbor in each part of $W$.
Finally, $S$ misses $U$ and at most one vertex of $X$ sees $U$, so at most one vertex of $W$ sees the tiny classes. Thus \cref{lem:9} applies with any color class of $\hat G[B-S]$ as $C^{t_0}$.
\end{proof}

\subsection{Strong connectivity and preserving accessible classes}

For certain families $\mc U$ of accessible classes,
\cref{lem:bipartite-component} gives a lower bound on the maximum
degree of $\hat G[B\cup\bigcup\mc U]$. We apply it first to the
classes reachable from the small class, to prove strong connectivity.
We then use the same bound to show that, after a vertex moves into the small class, every previously accessible color remains accessible.

\begin{lemma}\label{lem:bipartite-component}
Let $\vp$ be an almost equitable $\hat k$-coloring of $\hat G$ with small class $R$ and $b\ge1$ inaccessible classes.
Let $B=V(\hat G)\setminus\bigcup\mc A(\vp)$.
Suppose $\hat G[B]$ is $b$-colorable, and let $\mc U\subsetneq\mc A(\vp)$.
If $\mc U$ contains either $R$ or a class with an arc to $R$, then 
$\Delta(\hat G[B\cup\bigcup\mc U])>b+|\mc U|$.
\end{lemma}
\begin{proof}
Put $H=\hat G[B\cup\bigcup\mc U]$, $j=|\mc U|$, and $p=b+j<\hat k$. Suppose
$\Delta(H)\le p$. If $R\in\mc U$, then take $C_0=R$ and $H'=H$.
Otherwise some class $C_0\in \mc U$ has an arc to $R$, so move its witness $w$ from  $C_0$ to $R$ and let $H'=H-w$. 
In either case, $\Delta(H')\le p$. 
The classes $C\cap V(H')$ for $C\in\mc U$ are full except for $C_0\cap V(H')$, which is small.
Together with a proper $b$-coloring of $\hat G[B]$, we obtain a proper $p$-coloring $\psi$ of $H'$.
Since $|H'|=(j\hat s-1)+(b\hat s+1)=p\hat s$, an equitable $p$-coloring of $H'$ combined with the $\hat k-p$ full classes outside $H'$ gives an equitable $\hat k$-coloring of $\hat G$, a contradiction.

If $p=2$, then the bipartite graph $H'$ consists of paths and even cycles, so $H'$ is equitably $2$-colorable.
Thus $p\ge3$, and \cref{lem:lower-palette} gives a component $W\cong K_{p,p}$ of $H'$ such that every color class of every proper $p$-coloring of $H'-V(W)$ has size $\hat s-2$.
Since every vertex of $W$ has $p$ neighbors in $W$ and $\Delta(H)\le p$, $W$ is also a component of $H$.

Restrict $\psi$ to $H'-V(W)$. 
Comparing class sizes, we see that in $\vp$, $|C_0\cap V(W)|=1$ and $|C\cap V(W)|=2$ for every $C\in \mc U\setminus\{C_0\}$.
Thus $S=B\cap V(W)$ has size $2p-(2j-1)=2b+1$.
Every vertex of $S$ sees each class in $\mc U$ in $\vp$, and these neighbors lie in $W$ since $W$ is a component of $H$.
In particular, every vertex of $S$ sees the unique vertex of $C_0\cap V(W)$, so $S$ lies in one part of $W$. Let $X$ be the other part.
For each $C\in\mc U$, the set $C\cap V(W)$ meets $X$ and is independent, so it lies entirely in $X$.
Thus $S$ is an entire part of $W$, $p=2b+1$, and $j=b+1$.

Since $W$ is a component of $H$, $X$ misses $V(H)\setminus V(W)$. The $b$ color classes of $\psi$ on $B-S$ each have size $\hat s-2$.
Hence \cref{lem:8} applies in $\vp$ with the other $b$ classes in $\mc U$ as $C_1,\ldots,C_b$.
This gives an equitable $\hat k$-coloring of $\hat G$, a contradiction.
\end{proof}

\begin{lemma}\label{lem:10}
Let $\vp$ be an almost equitable $\hat k$-coloring of $\hat G$ with $b\ge1$ inaccessible classes.
Let $B=V(\hat G)\setminus\bigcup\mc A(\vp)$.
If $\hat G[B]$ is $b$-colorable, then
the subdigraph of $\ora{\mc R}(\hat G,\vp)$ induced by $\mc A(\vp)$ is strongly connected.
\end{lemma}
\begin{proof}
Let $R$ be the small class of $\vp$, let $a=\hat k-b$, and let $\mc U$ be the strong component of the subdigraph of $\ora{\mc R}(\hat G,\vp)$ induced by $\mc A(\vp)$ containing $R$.
Since every accessible class can reach $R$,
the component $\mc U$ is a sink.
Suppose $\mc U\ne\mc A(\vp)$, and let
$H=\hat G[B\cup\bigcup\mc U]$.
Every vertex of $B$ sees every accessible class. A vertex in $\bigcup\mc U$ missing a class in $\mc A(\vp)\setminus\mc U$ would witness an arc leaving the sink $\mc U$. Thus, for every $v\in V(H)$, $d_H(v)\leq d_{\hat G}(v)-(a-|\mc U|)\leq \hat k -a +|\mc U|=b+|\mc U|$.
Thus, $\Delta(H)\leq b+|\mc U|<\hat k$.
Since $R\in\mc U\subsetneq\mc A(\vp)$, \cref{lem:bipartite-component} in $\vp$ gives $\Delta(H)>b+|\mc U|$, a contradiction.
\end{proof}

\begin{lemma}\label{lem:11}
Let $\vp$ be an almost equitable $\hat k$-coloring of $\hat G$ with small class $R$ and $b\ge1$ inaccessible classes.
Let $A=\bigcup\mc A(\vp)$ and $B=V(\hat G)\setminus A$.
Suppose $\hat G[B]$ is $b$-colorable and every vertex of $B$ is good.
The following operations preserve the accessible colors and the partition $(A,B)$, as well as extremality if $\vp$ is extremal.
\begin{enumerate}[label=\textup{(\roman*)}]
\item Move a vertex $w$ from a full class $C$ into the current small class $R'$ whenever $w$ misses $R'$. 
In particular, shift witnesses along any  directed path from a full class to $R$.

\item Let $\ora{P}$ be a  directed path from $R$ to a full
accessible class $C$. Choose witnesses along $\ora{P}$, and let $w$
be the witness for its last arc.
If distinct vertices $x_1,x_2\in C$ miss $R$, then move the chosen
witnesses along $\ora{P}$ and put $x_1,x_2$ into $R$.
The new small class is $C-\{x_1,x_2\}+w$.
\end{enumerate}
\end{lemma}
\begin{proof}
Let $a=\hat k-b$. For \textup{(i)}, $C$ is accessible since $w$ misses $R$.
Move $w$ from $C$ to $R$. 
Every vertex $y$ of $B$ sees $C-w$ by \cref{lem:solo-witness}\textup{(i)}, since $C-w$ is small by this move, and $y$ still sees the other old accessible classes. 
Thus no  inaccessible color becomes  accessible by this move.

Both changed colors remain accessible, since $C-w$ is small and $w$ can return to $C-w$. 
Let $\mc U$ be the family of original accessible classes whose colors are no longer accessible. 
Suppose $\mc U$ is not empty. 
On an original path from a class in $\mc U$ to $R$, let $C_1\to C_2$ be the first arc leaving $\mc U$.
Since the color of $C_2$ remains accessible and that of $C_1$ does
not, the arc $C_1\to C_2$ disappeared.
The class $C_1$ has not changed, since both changed colors remain
accessible. Thus $C_2$ gained $w$, so $C_2=R$.
Hence $\mc U$ is a proper subfamily of the old accessible classes containing a class with an arc to $R$. By \cref{lem:bipartite-component}
in $\vp$, the graph $H=\hat G[B\cup\bigcup\mc U]$ satisfies
$\Delta(H)>b+|\mc U|$. But $H$ is induced by the new inaccessible side. 
Each $v\in V(H)$ has a neighbor outside $H$ in each of the
$a-|\mc U|$ accessible classes, so
$d_H(v)\le d_{\hat G}(v)-(a-|\mc U|)\le b+|\mc U|$. This contradiction proves \textup{(i)}.
The partition is preserved, so the move may be repeated.

For \textup{(ii)}, first move $x_1$ into $R$. The chosen witnesses still give a path from $R+x_1$ to the small class $C-x_1$, since
the only target on $\ora{P}$ that changed was $C$, which shrank. 
Shift the witnesses along $\ora{P}$. 
The resulting small class is a subset of $R+x_1$, which $x_2$ misses because $x_2$ misses $R$ and belonged to the same class as $x_1$. 
Move $x_2$ into this small class.
By \textup{(i)}, these moves preserve the accessible colors and the partition, and they leave $C-\{x_1,x_2\}+w$ small.
\end{proof}

\section{Single-exit families}\label{sec:single-exit}

We study families of terminal classes in the recoloring digraph on the accessible classes. 
We use paths through these families to find distinct neighbors in a terminal class for certain vertices of $\hat B$. 
These matchings rule out $\hat b=1$.

Let $\ora{\mc D}$ be a subdigraph of a recoloring digraph.
Suppose $\ora{\mc D}$ has at least two vertices, and fix a vertex $R$ that every vertex of $\ora{\mc D}$ can reach.
We call $R$ the \emph{root}. For each vertex $C$ of $\ora{\mc D}$, let $\mc T(C)$ be the set of vertices $C_1\ne C$ for which every directed path from $C_1$ to $R$ contains $C$. Thus $\mc T(R)$ consists of all nonroot vertices. 
We call $C$ \emph{terminal} if $\mc T(C)=\emptyset$ and \emph{nonterminal} otherwise.
A nonempty set $\mc E$ of nonroot vertices has a \emph{single exit}
$E$ if $E$ is the unique vertex outside $\mc E$ that receives an arc from a member of $\mc E$. We call $\mc E$
a \emph{single-exit family} if it has a single exit, every member of
$\mc E$ is terminal, and $\ora{\mc D}[\mc E]$ is strongly connected.

For any almost equitable coloring $\vp$ on $(\hat A,\hat B)$, a \emph{single-exit family of $\vp$} is a single-exit family in the subdigraph of $\ora{\mc R}(\hat G,\vp)$ induced by $\mc A(\vp)$, rooted at the small class of $\vp$.
In this setting, the definition of terminal is equivalent to a terminal color class.
Kierstead, Kostochka, Mydlarz, and Szemer\'edi use the small
class as the root of an in-branching on the accessible
classes~\cite[Section~3.3]{KKMS10}. 
The definition of a terminal class and the sets $\mc T(C)$ follow Kierstead and Kostochka~\cite{KK08,KK15}.

\begin{lemma}\label{lem:6}
Let $\vp$ be an almost  equitable coloring on $(\hat A,\hat B)$, and let $\ora{\mc D}$ be a subdigraph of $\ora{\mc R}(\hat G,\vp)$ with at least two vertices and root $R$. Let $C$ be a nonterminal vertex of $\ora{\mc D}$.
\begin{enumerate}[label=\textup{(\roman*)}]
\item The set $\mc T(C)$
contains a single-exit family $\mc E$. 
\item If $C$ minimizes $|\mc T(C)|$ among the nonterminal vertices of $\ora{\mc D}$, then $\mc E$ can be chosen with exit $C$.
\end{enumerate}
Every single-exit family of $\vp$ has size at least $\hat b$.
\end{lemma}

\begin{proof}
Choose $E$ to minimize $|\mc T(E)|$ subject to
$\emptyset\ne\mc T(E)\subseteq\mc T(C)$.
We use two observations of Kierstead and Kostochka~\cite[Section~2]{KK15}.

First, if $C_1\in\mc T(E)$, then $\mc T(C_1)\subsetneq\mc T(E)$.
Indeed, for each $C_2\in\mc T(C_1)$, every  path from $C_2$ to $R$ passes through $C_1$, and its subpath from $C_1$ to $R$ passes through $E$. Thus $E$ occurs strictly after $C_1$, so
$C_2\ne E$ and $C_2\in\mc T(E)$. The inclusion is strict since $C_1\in\mc T(E)\setminus\mc T(C_1)$.
Hence every $C_1\in\mc T(E)$ is terminal, since otherwise $\mc T(C_1)$ would be a smaller nonempty set contained in $\mc T(C)$.

Second, every arc leaving $\mc T(E)$ ends at $E$. Indeed, if an arc $C_1\to C'$ leaves $\mc T(E)$ and $C'\ne E$, then $C'$ has a path to $R$ avoiding $E$. Thus $C_1$ can reach $R$ without passing through $E$, a contradiction.

Contracting the strongly connected components of $\ora{\mc D}[\mc T(E)]$
gives a nonempty finite acyclic digraph. Thus $\ora{\mc D}[\mc T(E)]$ has
a sink component $\mc E$. Since the vertices of $\mc E$ can reach $R\notin\mc E$, there exists an arc leaving $\mc E$ in $\ora{\mc D}$.
This arc leaves $\mc T(E)$, so ends at $E$ by the second observation above. 
Hence $\mc E$ is a single-exit family in $\mc T(C)$ with exit $E$, proving (i). If $C$ minimizes $|\mc T(C)|$ among the nonterminal vertices, we may take $E=C$, proving (ii).

Finally, let $\mc E$ be a single-exit family of $\vp$.
If $\hat b=1$, then $|\mc E|\ge1$ by definition. If $\hat b\ge2$, then \cref{lem:5}(iii)  with $\mc S=\mc E$ and $q=1$ gives $|\mc E|\ge\hat b$, as in the proof
of~\cite[Corollary~26]{KK15}.
\end{proof}

The proof of~\cite[Proposition~28]{KK15} preserves paths after moving one witness into the small class. 
The following lemma uses this idea for a shift along a path.

\begin{lemma}
\label{lem:paths-to-exit}
Let $\vp$ be an almost equitable coloring on $(\hat A,\hat B)$ with small
class $R$. Let $T$ belong to a single-exit family $\mc E$ of $\vp$ with exit $E$.
Given any $C\in\mc A(\vp)\setminus\{T,E\}$,
there is a directed
path $\ora{P}$ in $\ora{\mc R}(\hat G,\vp)$ from $T$ to $E$ whose internal classes lie in
$\mc E\setminus\{C\}$.
Moreover, shifting witnesses along any  directed path from
$E$ to $R$ preserves every member of $\mc E$, and the same witnesses
on $\ora{P}$ give a path from $T$ to the new small class.
\end{lemma}
\begin{proof}
Fix $C\in\mc A(\vp)\setminus\{T,E\}$.
Choose a  directed path $\ora{P}'$ from $T$ to $R$.
If $C\in\mc E$, then $C$ is terminal, so $T$ can reach $R$ after $C$ is deleted; choose $\ora{P}'$ to avoid $C$. 
Since $R\notin\mc E$ and $E$ is the single exit of $\mc E$, the first class of $\ora{P}'$ outside $\mc E$ is $E$.
Let $\ora{P}$ be the initial segment of $\ora{P}'$ from $T$ to $E$, so all internal classes of $\ora{P}$ lie in $\mc E$.
If $C\in\mc E$, then $\ora{P}$ avoids $C$ by the choice of $\ora{P}'$, otherwise $C\notin\mc E$, so $E$ is the only class of $\ora{P}$ outside
$\mc E$, and $E\ne C$.

Now shift witnesses along any  directed path from $E$ to $R$.
This path avoids $\mc E$, since $E$ is the exit of $\mc E$.
Hence the shift preserves every class of $\mc E$, and the new small class $E'$ is contained in $E$. If $E=R$, then no shift is needed and $E'=E$.
Every arc of $\ora{P}$ except the last has both ends in $\mc E$, so its witness is unchanged. The witness for the last arc remains in its class and misses $E'$, since it missed $E$. 
Thus the same witnesses give a path from $T$ to $E'$.
\end{proof}

A vertex $v\in\hat A$ is \emph{low}, \emph{medium}, \emph{high} if $d_{\hat B}(v)\le\hat b+1$, $d_{\hat B}(v)=\hat b+2$, $d_{\hat B}(v)\ge\hat b+3$, respectively.
In any almost equitable coloring on $(\hat A,\hat B)$, a non-low vertex misses at least one other accessible class, and a high vertex
misses at least two, since $\hat k=\hat a+\hat b$.

\begin{lemma}\label{lem:14}
Let $\vp$ be an almost equitable coloring on $(\hat A,\hat B)$.
\begin{enumerate}[label=\textup{(\roman*)}]
\item Every terminal class of $\vp$ has at least two non-low vertices.
\item Let $\mc E$ be a single-exit family of $\vp$ with exit $E$.
Every vertex $v$ of a member of $\mc E$
satisfies $d_{\hat B}(v)\leq\hat b+|\mc E|+1$, with equality only if
$v$ misses $E$ and every member of $\mc E$.
If, in addition, $\hat b\ge3$ and $|\mc E|\le2\hat b-2$, then each
member of $\mc E$ has at least two high vertices.
\end{enumerate}
\end{lemma}
\begin{proof}
For \textup{(i)}, suppose a terminal class $T$ has at most one non-low vertex. If $T$ has a non-low vertex $x$, then $d_{\hat A}(x)\le\hat k-(\hat b+2)=\hat a-2$, so $x$ misses an accessible class that is not $T$, so $x$ is movable.
Otherwise, choose $x$ to witness the first arc of a path from $T$ to the small class. In either case, $x$ is movable and every vertex of $T-x$ is low.
By \cref{lem:solo-witness}\textup{(ii)}, $x$ witnesses the first arc of a  directed path $\ora{P}$ from $T$ to the small class. Shifting along $\ora{P}$ makes $T-x$ small and preserves the partition $(\hat A,\hat B)$ by \cref{lem:11}\textup{(i)}.
Since every vertex in $T-x$ is low, \cref{lem:class-neighbors}\textup{(i)}
implies $\Delta(\hat G[\hat B\cup(T-x)])\leq\hat b+1$.
Since $\hat a\ge3$, this contradicts \cref{lem:bipartite-component}
applied to $\mc U=\{T-x\}$ in coloring obtained by shifting along $\ora{P}$.

For \textup{(ii)}, every vertex $v$ of a member of $\mc E$ sees all $\hat a-|\mc E|-1$ accessible classes outside $\mc E\cup\{E\}$.
Indeed, if $v\in T\in\mc E$ misses a class $C\in\mc A(\vp)\setminus(\mc E\cup\{E\})$, then the arc $T\to C$ exists, contradicting the uniqueness of the exit.
Hence $d_{\hat B}(v)\le\hat k-(\hat a-|\mc E|-1)=\hat b+|\mc E|+1$, with equality only if $v$ misses every member of $\mc E\cup\{E\}$.

Now suppose $\hat b\ge3$ and $|\mc E|\le2\hat b-2$.
If a member $T\in\mc E$ has at most one high vertex, then, since $T$ is terminal, \textup{(i)} gives at least one medium vertex.
In the sum in \cref{lem:5}\textup{(i)}, the possible high vertex contributes at most $(\hat b+|\mc E|+1)-2\hat b\le\hat b-1$.
The medium vertex is movable and contributes $2-\hat b$, and every other vertex contributes at most $0$.
Thus the sum is at most $(\hat b-1)+(2-\hat b)=1$, contradicting \cref{lem:5}\textup{(i)}.
\end{proof}

\begin{lemma}\label{lem:family-common-neighbors}
Let $\vp$ be an almost equitable coloring on $(\hat A,\hat B)$, and
let $\mc E$ be a single-exit family of $\vp$ with $|\mc E|=\hat b$.
For every set $S\subseteq\hat B$ of size $2\hat b+1$, some member of
$\mc E$ contains at most one vertex adjacent to every vertex of $S$.
\end{lemma}
\begin{proof}
Fix an $S$.
Suppose that each member of $\mc E$ contains two vertices adjacent to every vertex of $S$. Let $X$ consist of two such vertices from each member of $\mc E$.
For every $x\in X$, \cref{lem:14}\textup{(ii)} implies $d_{\hat B}(x)\le2\hat b+1$, and equality holds since $|S|=2\hat b+1$.
Thus $N_{\hat B}(x)=S$, and $x$ misses every member of $\mc E$ and its exit $E$.

Shift along a  path from $E$ to the small class to obtain a coloring $\psi$, which preserves every member of $\mc E$ by \cref{lem:paths-to-exit} and the partition $(\hat A,\hat B)$ by \cref{lem:11}(i); let $E'\subseteq E$ be the resulting small class.
Each $y\in S$ sees all $2\hat b$ vertices of $X$ and each of the $\hat a-\hat b$ accessible classes outside $\mc E$. Since
$2\hat b+(\hat a-\hat b)=\hat k$, $y$ has exactly one neighbor in each accessible class outside $\mc E$ and $y$ has no neighbor in
any member of $\mc E$ outside $X$.

By \cref{lem:10}, the subdigraph of $\ora{\mc R}(\hat G,\psi)$ induced by $\mc A(\psi)$ is strongly connected.
Take a shortest directed path from $E'$ to a member of $\mc E$. Let its last arc be $C\to T$, with witness $w\in C$, so $C\notin\mc E$ and $T\in\mc E$.
Both vertices of $X\cap T$ miss $E'$, so by \cref{lem:11}\textup{(ii)}, $(T-X)+w$ can be made small.
Each $y\in S$ is good by \cref{lem:4}, so it sees $(T-X)+w$ by \cref{lem:solo-witness}\textup{(i)}. Since $y$ misses $T-X$, it sees $w$, its unique neighbor in $C$ in $\psi$.
If $C\ne E'$, then $C\to T\to E'$ is a  directed path in $\psi$, since either vertex of $X\cap T$ witnesses $T\to E'$.
Its first arc is witnessed by the solo neighbor $w$ of $y$, contrary to \cref{lem:solo-witness}\textup{(i)}.

Thus $C=E'$. In $\psi$, $X+w$ is independent and complete to $S$,
with one vertex in $E'$ and two in each member of $\mc E$.
Among the vertices of $X+w$, only $w$ can see the remainders of these classes or $\hat B-S$.
By \cref{lem:4}, $\hat G[\hat B-S]$ is equitably $\hat b$-colorable,
so \cref{lem:8}, applied in $\psi$ with $C_0=E'$, the members of $\mc E$ as $C_1,\ldots,C_{\hat b}$, and $X+w$ as its set $X$, gives an equitable $\hat k$-coloring of $\hat G$, a contradiction.
\end{proof}

\begin{lemma}\label{lem:strict-family}
Let $\vp$ be an extremal almost equitable coloring on $(\hat A,\hat B)$.
If $\hat b\ge2$, then every single-exit family of $\vp$ has at least $\hat b+1$ members.
\end{lemma}
\begin{proof}
By \cref{lem:6}, it suffices to exclude a family $\mc E$ of size $\hat b$.
Let $E$ be its exit. By \cref{lem:14}\textup{(ii)}, every vertex $v$ of a member of $\mc E$ satisfies $d_{\hat B}(v)\leq2\hat b+1$, moreover, the set $X$ of such $v$ where equality holds misses every
member of $\mc E$ and its exit $E$.
In the sum in \cref{lem:5}\textup{(i)}, only vertices of $X$ have positive contribution, which is $1$. Since each member $T\in\mc E$ is terminal and the sum is at least $2$, each $T$ contains at least
two vertices of $X$.

Fix a member $T\in\mc E$ and put $I=T\setminus X$ and $h=|T\cap X|$.
For any $h$-subset $Y\subseteq X$, redistribute $X$ among the members of $\mc E$, while keeping their sizes and putting $Y$ into $T$.
This is possible since $X$ misses every member of $\mc E$.
Each non-low $v\in I\cup Y$ has at most $\hat a-2$ neighbors in $\hat A$ and since the exit is unique, $v$ saw every original accessible class not in $\mc E\cup\{E\}$.
Thus $v$ misses either $E$ or another member $T'\in\mc E$.
In the latter case, $T'$ contains a vertex $v'$ of $X$, since redistribution of $X$ preserves the number of such vertices in each member. Thus, $v'$ witnesses the arc $T'\to E$.

A  path $\ora{P}$ from $E$ to the small class in $\vp$ avoids $\mc E$, since otherwise it would have to return to $E$.
Thus $\ora{P}$ survives the redistribution.
Start with the arc witnessed by $v$, follow $T'\to E$ if needed, and then follow $\ora{P}$. Shifting along this path makes $(I\cup Y)-v$ small.

Let $U$ be the set of low vertices of $I$. 
Apply \cref{lem:tree-count} with $W=X$ and with $I\setminus U$ as its set $R$.
Every vertex of $(I\setminus U)\cup Y$ is not low, so the preceding argument applies to each of them.
Since $I\setminus U\subseteq T\setminus X$, we have $d_{\hat B}(v)\le2\hat b$ for $v\in I\setminus U$, $h=\hat s-|I|\ge2$, and $q=|X|-h\ge2(\hat b-1)\ge1$.
The last part of \cref{lem:tree-count} gives $2\hat b+1$ common neighbors of $X$ in $\hat B$.
Since $X$ contains at least two vertices from each original member of $\mc E$, this contradicts \cref{lem:family-common-neighbors}.
\end{proof}


\subsection{Recoloring and matching at a terminal class}

At a member $T$ of a single-exit family, we show how to move two
non-low vertices out of $T$ and bring one vertex back, making the
class of color $T$ small. 
We first bound the size of the exceptional set $B_T$ defined below.
We then use these recolorings to obtain a matching for certain independent sets in
$\hat B$. 
When $\hat b=1$, this matching would require more low vertices than $T$ contains, a contradiction. 

For a member $T$ of a single-exit family of an almost equitable coloring
on $(\hat A,\hat B)$, let $B_T$ consist of the vertices $y\in\hat B$
with $d_T(y)=2$ and $d_{\hat B}(y)\ge\hat b-1$ that see some
$z\in\hat A\setminus T$ missing $T$.

\begin{lemma}\label{lem:return-path}
Let $\vp$ be an almost equitable coloring on $(\hat A,\hat B)$, and
let $T$ belong to a single-exit family $\mc E$ of $\vp$.
If $\hat b\ge2$, then $B_T=\emptyset$.
If $\hat b=1$, then $|B_T|\le2$.
\end{lemma}
\begin{proof}
Let $E$ be the exit of $\mc E$ and $R$ the small class of $\vp$.
We may assume $B_T$ is not empty.
Let $y\in B_T$, and choose a neighbor $z\in \hat A\setminus T$ of $y$ that misses $T$.
Let $C'\in\mc A(\vp)$ be the class containing $z$.
By \cref{lem:4} $y$ is good, $y$ has a neighbor in each of the accessible classes. 
Since $y$ has two neighbors in $T$ and at least $\hat b-1$ neighbors in $\hat B$, we know  $\hat k\geq d_{\hat G}(y)\ge 2+(\hat a-1)+(\hat b-1)=\hat k$. 
Thus, $y$ has exactly one neighbor in each accessible class except $T$.
In particular, $y\in S_z$ and $z$ is movable because it misses $T$. 
\cref{lem:solo-witness}\textup{(ii)} implies that $C'$ is not terminal so $C'\notin\mc E$.

Let $x\in T$ witness an arc $T\to C$ with $C\in\mc A(\vp)$.
Since $T$ is terminal, $C$ can reach $R$ along a path avoiding $T$.
Thus $T\to C$ starts a  path $\ora P$ to $R$.
Every later witness lies outside $T$, so if it saw $y$, then it would be a solo neighbor of $y$, contradicting \cref{lem:solo-witness}\textup{(i)}.
In particular, $z$ is not one of the chosen witnesses.
Shift along $\ora P$, making $T-x$ small, and move $z$ into $T-x$.
The class of color $C'$ is
now small, so $y$ sees it by \cref{lem:solo-witness}\textup{(i)}.
Since $y$ misses $C'-z$, it must see a vertex moved into $C'$. Every witness after $x$ misses $y$, so this vertex is $x$.
Thus $C=C'$ and $y$ sees $x$.

Every arc out of $T$ in the subdigraph of $\ora{\mc R}(\hat G,\vp)$ induced by $\mc A(\vp)$ therefore ends at $C'\notin\mc E$, so $C'=E$. 
Since the subdigraph of $\ora{\mc R}(\hat G,\vp)$ induced by $\mc E$ is strongly connected by the definition of a single-exit family, $\mc E=\{T\}$. 
Hence $\hat b\le|\mc E|=1$ by \cref{lem:6}, proving $B_T=\emptyset$ whenever $\hat b\ge2$.
For $\hat b=1$, fix two non-low vertices $x_1,x_2\in T$ by
\cref{lem:14}\textup{(i)}. 
Both are movable, so the preceding argument
shows that every $y\in B_T$ sees both. Since $\mc E=\{T\}$,
\cref{lem:family-common-neighbors} rules out a set $S\subseteq B_T$ of size three.
Thus $|B_T|\le2$.
\end{proof}

For a member $T$ of a single-exit family of an almost equitable coloring on $(\hat A,\hat B)$ and distinct $x_1,x_2\in T$, a \emph{return vertex}
for the pair is a vertex $z\in\hat A\setminus T$ that misses $T$
and for which $T-\{x_1,x_2\}+z$ can be made small.

\begin{lemma}
\label{lem:routing}
Let $\vp$ be an almost equitable coloring on $(\hat A,\hat B)$, and let $T$ belong to a single-exit family $\mc E$ of $\vp$.
Every pair of distinct non-low vertices in $T$ has a return vertex.
If $\hat b\ge3$ and $|\mc E|\le2\hat b-2$, then there is a return vertex $z_T$ with $d_{\hat B}(z_T)\le \hat b+|\mc E|+1$ that works for every pair of high vertices in $T$.
\end{lemma}
\begin{proof}
Let $E$ be the exit of $\mc E$ and let $R$ be the small class of $\vp$.
Let $x_1,x_2$ be distinct non-low vertices in $T$ where $x_i$ misses a class $C_i\in\mc A(\vp)\setminus\{T\}$. 
If possible, then choose $C_1\neq C_2$. 
Otherwise, both $x_1, x_2$ are medium vertices and let $C=C_1=C_2$.
Recall that $T$ is terminal. 
Shift from $C$ to $R$ along a path avoiding $T$ to obtain $\psi$. Thus $T$ remains accessible by \cref{lem:11}\textup{(i)}.
The subdigraph of $\ora{\mc R}(\hat G,\psi)$ induced by $\mc A(\psi)$ is strongly connected by \cref{lem:10}, so there is a directed path from the new small class $C'\subseteq C$ to $T$.
Both vertices $x_1,x_2$ miss $C'$, so \cref{lem:11}\textup{(ii)} gives a return vertex.

For distinct $C_1,C_2$, let $\mc E'=\mc E\setminus\{T\}$ and work in
$\ora{\mc R}(\hat G,\vp)[\mc E\cup\{E\}]$.
Fix nonempty $\mc S\subseteq \mc E'$ and $T'\in\mc S$.
By strong connectivity, a path within $\mc E$ from $T'$ to $T$ first
leaves $\mc S$ at some $C$. 
Applying \cref{lem:paths-to-exit} to $T'$ and $C$ gives a path from $T'$ to $E$ avoiding $C$, hence a second outside target.
If deleting one class $C_0$ separated $\{C_1,C_2\}$ from $\{T,E\}$, the classes reachable from $\{C_1, C_2\}\setminus\{C_0\}$ would form a nonempty subset of $\mc E'$ whose only possible outside target was $C_0$, a contradiction.
Thus \cref{thm:menger} gives two vertex-disjoint paths from $\{C_1, C_2\}$ to $\{T, E\}$, allowing a trivial path at $E$.

Extend the path to $E$ to $R$ along a  path, which avoids $\mc E$ since the exit is unique. 
Send each $x_i$ to $C_i$ and shift witnesses along the two paths. 
The new small class is $T-\{x_1,x_2\}+z$, where $z$ witnesses the last arc into $T$.

Suppose $\hat b\ge3$ and $|\mc E|\le2\hat b-2$. 
If $x_1, x_2$ are high, then we may choose $C_1\neq C_2$. 
Delete $T$. 
Every nonempty $\mc S\subseteq\mc E'$ still has at least one outside target. 
If $\mc S$ has exactly one, then $\mc S$  had two before deleting $T$, so $|\mc S|\ge \hat b-1$ by \cref{lem:5}\textup{(iii)}.
Choose $\mc Q\subseteq\mc E'$ inclusion-minimal with exactly one outside target; such a set exists since the only outside target of $\mc E'$ is $E$.

Every such $\mc S$ meets $\mc Q$, since $|\mc E'|=|\mc E|-1\leq 2\hat b-3$.
Now $\mc S\cup\mc Q\subseteq \mc E'$ has an outside target, so one set has its only outside target outside $\mc S\cup \mc Q$. 
Every arc leaving $\mc S\cap \mc Q$ therefore leaves the
other set and ends at its only outside target. 
Now $\mc S\cap \mc Q$ thus has exactly one outside target, so $\mc Q\subseteq\mc S$ by minimality.

Restore $T$ with a single incoming arc from $\mc Q$. Every set that lost its second target regains $T$, so the two paths still exist and the path to $T$ uses this arc. Its witness $z_T$ works for every
high pair, with $d_{\hat B}(z_T)\le \hat b+|\mc E|+1$ by \cref{lem:14}\textup{(ii)}.
\end{proof}

\begin{lemma}
\label{lem:deficient-exchange}
Let $\vp$ be an almost equitable coloring on $(\hat A,\hat B)$,
and let $T$ belong to a single-exit family $\mc E$ of $\vp$.
Let $Y\subseteq \hat B\setminus B_T$ be independent. Choose pairwise disjoint
$\hat b$-cliques in $\hat G[\hat B]$, each with at most one edge to the rest of $\hat B$
(none if $\hat b=2$). 
Let $Y'\subseteq Y$ consist of the vertices of $Y$ that lie in $\SN(T)$ or belong to a chosen clique.
\begin{enumerate}[label=\textup{(\roman*)}]
\item If $Y'=Y$, then there is a matching between $Y$ and the low
vertices of $T$ that covers $Y$.

\item Suppose $\hat b\ge3$ and $|\mc E|\le2\hat b-2$, and let $z_T$ be a return vertex
with $d_{\hat B}(z_T)\le \hat b+|\mc E|+1$ that works for every pair of high vertices in $T$.
If $Y\setminus Y'=\{y''\}$, where $d_T(y'')=2$ and $y''$ misses $z_T$,
then there is a matching between $Y$ and the non-high vertices of $T$
that covers $Y$.
\end{enumerate}
\end{lemma}
\begin{proof}
\emph{A minimal deficient set.}
If the claimed matching does not exist, then \cref{thm:hall} gives an inclusion-minimal
$U\subseteq Y$ with $|N|<|U|$, where $N$ consists of the neighbors of
$U$ among the low vertices of $T$ in \textup{(i)} and among the
non-high vertices of $T$ in \textup{(ii)}. Deleting any member of $U$
leaves at least $|U|-1$ neighbors, so $|N|=|U|-1$ and each $v\in N$
has at least two neighbors in $U$.

In \textup{(ii)}, applying \textup{(i)} to $Y'$ gives a matching
between $Y'$ and the low vertices of $T$ that covers $Y'$. Its edges
at $U\cap Y'$ have distinct low endpoints in $N$. 
Since $|N|<|U|$, $U$ must contain $y''$, and there is a perfect matching between $U-y''$ and $N$.
Thus every vertex of $N$ is low in both (i) and (ii). 

Each $y\in U$ has at most two neighbors in $T$. 
Indeed, if $y\in\SN(T)$ or $y=y''$, then $d_T(y)\leq 2$ by definition, and if $y$ belongs to a chosen $\hat b$-clique, then $d_{\hat B}(y)\geq \hat b-1$, so $d_T(y)\leq (\hat b+1)-d_{\hat B}(y)\leq 2$ by \cref{lem:class-neighbors}\textup{(i)}.
Hence at most $2|U|-2|N|=2$ edges join $U$ to non-low vertices of $T$.
By \cref{lem:14}\textup{(i)}, choose two distinct non-low vertices $x_1,x_2\in T$ that include all non-low neighbors of $U$ in $T$. 
In \textup{(ii)}, $U$ misses every medium vertex of $T$, so by \cref{lem:14}\textup{(ii)} we may choose $x_1,x_2$ both high.

\emph{Excluding solo neighbors.}
We claim that no vertex of $U$ has a solo neighbor in $T$.
Suppose otherwise, and choose $y_0\in U$ with a solo neighbor $v_0$ in $T$.
By \cref{lem:4}, we may leave $y_0$ uncolored.
At step $i$, starting with $i=0$,
exchange the uncolored vertex $y_i$ with its solo neighbor $v_i$
in the current class of color $T$.
By \cref{lem:3}, this preserves the accessible colors and keeps the class of color $T$ terminal, and $v_i$ was immovable before the exchange.  
Thus, $v_i$ sees the other $\hat a-1$ accessible classes, so $d_{\hat B}(v_i)\leq \hat k-(\hat a-1)=\hat b+1$. 
Also, $v_i$ belongs to the original $T$ since the only vertices added to $T$ are $y_0, \ldots, y_{i-1}$, which are missed by $y_i$ since $U$ is independent. 
Thus $v_i$ is low and $v_i\in N$.

Choose a neighbor $y_{i+1}\in U\setminus\{y_i\}$ of $v_i$. 
Note that $y_{i+1}$ never entered $T$, since $v_i$ misses $y_0, \ldots, y_{i-1}$. 
Let $H_i$ be the graph induced by the vertices outside the current accessible classes, with $y_{i+1}$ omitted.
For each $0\le h\le i$, both $y_h$ and $y_{h+1}$ are outside $H_i$, since $y_0,\ldots,y_i$ are now in the class of color $T$.
The only vertices of $H_i$ outside the original $\hat B$ are $v_0,\ldots,v_i$. They belong to the original $T$ and are independent, so $d_{H_i}(v_h)\le d_{\hat B}(v_h)-2\le \hat b-1$.
Each remaining vertex of the original $\hat B$ sees all $\hat a$ accessible classes and hence has degree at most $\hat b$ in $H_i$.
By \cref{lem:4}, we can equitably $\hat b$-color $H_i$ and leave $y_{i+1}$ uncolored.
All paths among the accessible classes survive, and maximality of $\hat a$ keeps the other colors inaccessible. 
Thus $y_{i+1}$ sees the current class of color $T$. 
It had at most two neighbors in the original $T$, one of which was $v_i$, and it misses $y_0,\ldots,y_i$.
Its remaining neighbor in the current class of color $T$ is therefore solo. 
Continuing would remove a distinct vertex of the finite set $N$ from $T$ at every step, a contradiction.

\emph{Replacing $N$ by $U$ in the terminal class.}
Every member of $U$ therefore has exactly two neighbors in the original $T$. 
By \cref{lem:routing}, there is a return vertex $z$ for which
$T-\{x_1,x_2\}+z$ can be made small. 
In \textup{(ii)}, take $z=z_T$.
Since no vertex of $U$ has a solo neighbor in $T$, each $y\in U\cap Y'$ belongs to a chosen $\hat b$-clique, thus $d_{\hat B}(y)\ge \hat b-1$.
Since $d_T(y)=2$ and $y\notin B_T$, $y$ misses $z$ by the definition of $B_T$.  
In \textup{(ii)}, $y''$ misses $z_T$ by hypothesis. 
All neighbors of $U$ in the small class now lie in $N$, so replacing $N$ by the independent set $U$ makes the class of color $T$ full. 

\emph{Coloring the complement.}
We now equitably $\hat b$-color $H=\hat G[(\hat B\setminus U)\cup N]$, which has $\hat b\hat s$ vertices. 
For each $v\in N$, we have $d_H(v)\le d_{\hat B}(v)-2\le \hat b-1$ since $N\subseteq T$ is independent.
By \cref{lem:4}, $H$ is equitably $\hat b$-colorable whenever $d_H(v)\leq \hat b$ for $v\in \hat B\setminus U$.
This holds for $\hat b=1$, since $\hat B$ is independent.

The members of $U\cap Y'$ lie in distinct chosen $\hat b$-cliques since $U$ is independent. 
Since $|U\cap Y'|\ge |U|-1=|N|$, choose $|N|$ of these $\hat b$-cliques and remove from each its unique vertex in $U$.
Each retained vertex $x$ satisfies $d_H(x)\le d_{\hat B}(x)-1+d_T(x)\le \hat b$ by \cref{lem:class-neighbors}\textup{(i)}.

We will color one vertex of $N$ and one clique at a time. 
Let $t$ be the number of cliques (and thus vertices of $N$) left to color. 
If the remaining part has maximum degree at most $\hat b$, then \cref{lem:4} gives an equitable $\hat b$-coloring; this includes $t=0$.
Otherwise, a vertex $y$ of degree greater than $\hat b$ in the remaining part lies in $\hat B$ outside the remaining cliques,  so $y$ sees a remaining vertex of $N$ since $\Delta(\hat G[\hat B])\leq \hat b$. 
Each remaining $v\in N$ has $d_H(v)\leq \hat b-1$, and one of these edges goes to $y$, so fewer than $(\hat b-1)t$ edges join the remaining vertices of $N$ to the remaining cliques. Choose a remaining $(\hat b-1)$-clique $K$ with at most $\hat b-2$ such edges and choose a remaining $v\in N$, adjacent to $K$ if possible. 
Delete $K$ and $v$ and color the smaller graph by induction.

Color $v$ with a color $c$ not on its neighborhood, which is possible since $d_H(v)\leq \hat b-1$.
We now color $K$ with the other $\hat b-1$ colors.
We count the number of forbidden pairs $(u', c')$ where $u'\in K$ and $c'$ is a color. 
At most one (none if $\hat b=2$) pair is forbidden by the edges from $K$ to the rest of $\hat B$.
Edges, if any, between $K$ and $N$ forbid pairs, except the edge between $v$ and a vertex of $K$ since the color $c$ is already excluded.
Thus the edges to $N$ forbid at most $\hat b-3$ pairs when $\hat b\ge3$, and none when $\hat b=2$.
In total, fewer than $\hat b-1$ pairs are forbidden, so by \cref{lem:few-forbidden} $K\cup\{v\}$ has an equitable $\hat b$-coloring. 
This completes an equitable $\hat b$-coloring of $H$, and hence an equitable $\hat k$-coloring of $\hat G$, a contradiction.
\end{proof}

\begin{lemma}\label{lem:one}
The maximum number $\hat a$ of accessible classes in an almost equitable $\hat k$-coloring of the least counterexample $\hat G$ is at most
$\hat k-2$. Equivalently, $\hat b\ge2$.
\end{lemma}
\begin{proof}
Let $\vp$ be the extremal coloring giving the fixed partition $(\hat A,\hat B)$ in \cref{lem:4}, and let $R$ be its small class.
Suppose to the contrary that $\hat b\leq 1$.
By \cref{lem:4}, $\hat b\geq 1$, so $\hat b=1$. 
Since $\hat a=\hat k-1\ge2$, $R$ is nonterminal in the subdigraph of $\ora{\mc R}(\hat G,\vp)$ induced by $\mc A(\vp)$.
By \cref{lem:6}\textup{(i)}, $\mc T(R)$ contains a single-exit family $\mc E$. Choose a member $T\in\mc E$.
Then $\hat B$ is an independent set of size $\hat s+1$ by \cref{lem:4}.
By \cref{lem:deficient-exchange}(i), there is a matching between  $\hat B\setminus B_T$ and the low vertices of $T$ that covers $\hat B\setminus B_T$. 
By \cref{lem:return-path}, $|\hat B\setminus B_T|\ge \hat s-1$, whereas $T$ has at most $\hat s-2$ low vertices by \cref{lem:14}\textup{(i)}, a
contradiction.
\end{proof}


\section{Matchings into accessible classes}\label{sec:matching}

Recall the least counterexample $\hat G$ on $\hat k\hat s$ vertices, the fixed partition $(\hat A,\hat B)$, and the numbers $\hat a$ and $\hat b$
of accessible and inaccessible, respectively, classes. 
In the proof of \cref{lem:one}, we ruled out $\hat b=1$ by counting at a single terminal class $T$. At least $\hat s-1$ vertices of $\hat B$ needed distinct low neighbors in $T$, but $T$ had at most $\hat s-2$ low vertices. We now have $\hat b\ge2$. We use the same idea but across several classes.

For an almost equitable coloring $\vp$ on $(\hat A,\hat B)$ and an accessible class $C\in\mc A(\vp)$, make the following choices. 
Choose a subset $Y_0(C)\subseteq\SN(C)$. 
Choose pairwise disjoint $\hat b$-cliques $Q_1,\ldots,Q_j$ in $\hat G[\hat B]$, all disjoint from $Y_0(C)$,
such that each $Q_i$ has at most one edge to $\hat B\setminus Q_i$ (none if $\hat b=2$).
In each $Q_i$, choose a \emph{candidate set} of at least $\hat b-1$ vertices.
Choose one vertex $q_i\in Q_i$ from the candidate set of $Q_i$ to be the \emph{clique representative}
of $Q_i$. 
We require $Y(C)=Y_0(C)\cup\{q_1,\ldots,q_j\}$  to be independent for every choice of representatives. 

A \emph{proposal} at $C$ is a vertex $y\in \hat B$ outside $Y_0(C)\cup Q_1\cup\cdots\cup Q_j$ such that $d_C(y)=2$ and $Y(C)\cup\{y\}$ is
independent for every choice of the clique representatives. Let $p_C$ be the number of proposals counted at $C$. Define the
\emph{weighted proposal count} at $C$ to be
$\wp(C)=|Y(C)|+\frac{p_C}{2\hat b-1}$.
Thus each vertex of $Y_0(C)$ and each $q_i$ counts once, and each counted proposal adds $\frac1{2\hat b-1}$, which reflects the fact that each low or medium vertex has at most $\hat b+2\le 2\hat b-1$ neighbors in $\hat B$ when $\hat b\ge3$.
For sets of classes $\mc V\subseteq\mc U$, write
$\wp(\mc U)=\sum_{C\in\mc U}\wp(C)$ and
$\wp(\mc U;\mc V)=\wp(\mc U)+\wp(\mc V)$, so each class in
$\mc V$ is counted twice.

In \cref{lem:12}, we bound $\wp(T)$ from above at one terminal class $T$.
In \cref{lem:20}, we use the components of $\hat G[\hat B]$ to bound the sum of these counts from below. 
We compare the two bounds after the two lemmas for the final contradiction.

\begin{lemma}\label{lem:12}
Let $T$ belong to a single-exit family $\mc E$ in an extremal coloring $\vp$ on the fixed partition $(\hat A, \hat B)$.
\begin{enumerate}
\renewcommand{\labelenumi}{\textup{(\roman{enumi})}}
\item If no proposals are counted at $T$, then $\wp(T)\le \hat s-2$.
\item If $\hat b\ge3$ and $|\mc E|\le2\hat b-2$, then there is a forbidden set $Z_T\subseteq \hat B$ of size at most $\hat b+|\mc E|+1$ such that $\wp(T)\le \hat s-2$ whenever all proposals counted at $T$ lie outside $Z_T$.
\end{enumerate}
\end{lemma}
\begin{proof}
For each choice of clique representatives, let $Y=Y(T)$.
Since $B_T=\emptyset$ by \cref{lem:return-path}, \cref{lem:deficient-exchange}\textup{(i)} gives a matching $M$ between $Y$ and the low vertices of $T$ that covers $Y$. 
Thus $|Y|\le\hat  s-2$ by \cref{lem:14}\textup{(i)}.
When $p_T=0$, this proves \textup{(i)}.

For \textup{(ii)}, $T$ has at least two high vertices by
\cref{lem:14}\textup{(ii)}, and by \cref{lem:routing} there is a
return vertex $z_T$ for every pair of high vertices with $d_{\hat B}(z_T)\le \hat b+|\mc E|+1$.
Let $Z_T=N_{\hat B}(z_T)$, and let $T_{ml}$ consist of the non-high  vertices of $T$. 
Suppose all counted
proposals lie outside $Z_T$. For each choice of representatives and each
counted proposal $y$, \cref{lem:deficient-exchange}\textup{(ii)} gives
a matching $M_y$ between $Y+y$ and $T_{ml}$ that covers $Y+y$.

Reserve the solo neighbors in $T$ of the vertices of $Y_0(T)$; the reserved vertices are distinct and low by $M$.
Whenever a vertex $q$ in the candidate set of $Q_i$ with no representative has exactly one unreserved neighbor $w$ in $T_{ml}$, choose $q_i=q$ and reserve $w$.
When this process stops, let $X$ consist of $Y_0(T)$ and the representatives chosen so far, and let $R$ be the set of
reserved vertices. 
Thus any matching covering $X$ in $T_{ml}$ must match $X$ to all of $R$.
For any candidate $q$ of an unrepresented clique $Q_i$, complete $X$ to a full choice $Y$ with $q_i=q$. Since $M$ matches $X$ to all of $R$, it matches $q$ to a vertex of $T_{ml}\setminus R$.
Since the process has stopped, $q$ has at least two neighbors in
$T_{ml}\setminus R$.

Now consider a counted proposal $y$ and any full choice $Y$ extending $X$.
The matching $M_y$ covers $Y+y$ in $T_{ml}$, so $y$ has a neighbor in $T_{ml}\setminus R$.

Thus the $|Y|-|R|$ remaining candidate sets and the $p_T$ proposals send at least $2(\hat b-1)(|Y|-|R|)+p_T$ edges to $T_{ml}\setminus R$.
At least $|Y|-|R|$ vertices of $T_{ml}\setminus R$ are low, since $M$ uses $|Y|$ low vertices. 
Each low and medium vertex in $T_{ml}$ has at most $\hat b+1\le2\hat b-2$ and at most $\hat b+2\leq 2\hat b-1$, respectively, neighbors in $\hat B$.
Hence $(2\hat b-2)(|Y|-|R|)+p_T\le(2\hat b-1)(|T_{ml}|-|R|)-(|Y|-|R|)$.
Thus, $\wp(T)=|Y|+\frac {p_T}{2\hat b-1}\le|T_{ml}|\le \hat s-2$ by \cref{lem:14}\textup{(ii)}.
\end{proof}

\begin{lemma}\label{lem:20}
Let $\vp$ be any extremal almost equitable $\hat k$-coloring of $\hat G$
on $(\hat A,\hat B)$. 
Let $t\in\{0,\ldots,\hat b-2\}$ be an integer, and let
$\mc A_0\subseteq\mc A(\vp)$ have size $2\hat b-t$. 
Mark one class $C^m$ in $\mc A_0$, and assign each unmarked class $C$ a forbidden set $Z_C\subseteq \hat B$ of size at most $h$.
We can choose the sets $Y_0(C)$, the cliques with their candidate sets,
and the proposals at each class, together with a set $\mc A_2$ of $t$ unmarked classes, so that the following hold.
\begin{enumerate}[label=\textup{(\roman*)}]
\item If $t=0$, then no proposals are counted and $\wp(\mc A_0)\ge 2|\hat B|$.

\item If $t>0$, then proposals are counted only at unmarked classes $C$
and only outside $Z_C$, and
$\wp(\mc A_0; \mc A_2)
\ge 2|\hat B|-\frac{th}{\hat b-1}$.
\end{enumerate}
\end{lemma}

\begin{proof}
\emph{Eligibility and weights.}
Call $y\in \hat B$ \emph{eligible} at $C\in\mc A_0$ if $d_C(y)=1$.
Since $y$ sees every accessible class, at most
$\sum_{C\in\mc A_0}(d_C(y)-1)\leq \sum_{C\in\mc A(\vp)}(d_C(y)-1)=d_{\hat G}(y)-d_{\hat B}(y)-\hat a\le \hat b-d_{\hat B}(y)$ classes in $\mc A_0$ are not eligible. 

Give the marked class $C^m$ weight $1$, and for each of the $2\hat b-t-1$ unmarked classes, give weight $1+\frac{t}{2\hat b-t-1}=\frac{2\hat b-1}{2\hat b-t-1}$.
For any current values of $\wp(C)$, let $\mc A'_2$ consist of the $t$ unmarked classes with the largest values. 
Then $\wp(\mc A'_2)\ge \frac{t}{2\hat b-t-1}\wp(\mc A_0\setminus\{C^m\})$.
Adding $\wp(\mc A_0)$ to both sides gives $2\wp(\mc A'_2)
+\wp(\mc A_0\setminus\mc A'_2)\ge \wp(C^m)
+\left(1+\frac{t}{2\hat b-t-1}\right)
\wp(\mc A_0\setminus\{C^m\})$.
In the last weighted sum, each unmarked proposal is worth $\left(1+\frac t{2\hat b-t-1}\right)\frac 1{2\hat b-1}=\frac{1}{2\hat b-t-1}$. 

\emph{Contributions of vertices of equal degree in $\hat G[\hat B]$.}
Let $\lambda=\frac t{\hat b-2}$ if $\hat b\neq 2$ and $\lambda=0$ if $\hat b=2$. 
Let $f(y)$ be the fraction of unmarked classes $C$ for which $y\in Z_C$, so $\sum_{y\in \hat B}f(y)\le h$.
Let $S\subseteq \hat B$ have size $|S|\in\{1, \ldots, \hat b-2\}$, and suppose $d_{\hat B}(y)=d$ for every $y\in S$. 
At each class $C$ where some vertex in $S$ is eligible, put one such vertex into $Y_0(C)$.
Since each $y\in S$  is eligible at least $(2\hat b-t)-(\hat b-d)=\hat b-t+d$ times, this contributes at least $\hat b-t+d$ to $\wp(\mc A_0)$.
When $t=0$, this gives $\hat b+d\ge d+|S|+2$. 

Assume $t>0$. 
For each $y\in S$ and $C\in\mc A_0$, assign credit $\gamma_C(y)=\frac{2-d_C(y)}{|S|}$.
If $C$ is unmarked and $y\notin Z_C$, then add $\frac\lambda{2\hat b-t-1}$ to $\gamma_C(y)$. 
Note that $d_C(y)\ge1$.

Suppose some vertex of $S$ is eligible at $C$. 
For $C=C^m$, the total credit $\sum_{y\in S}\gamma_{C}(y)\leq 1$.
If $C$ is unmarked, then $\sum_{y\in S}\gamma_C(y)\leq 1+\frac{|S|\lambda}{2\hat b-t-1}\le 1+\frac{t}{2\hat b-t-1}$, since
$|S|\lambda\le t$. 
In either case, the weighted contribution of the vertex put in $Y_0(C)$ is at least the total credit of $S$ at $C$.

If no vertex of $S$ is eligible at $C$, then $d_C(y)\ge2$ for every $y\in S$. 
A vertex with $d_C(y)\ge3$ has $\gamma_C(y)\le-\frac{1}{|S|}+\frac{\lambda}{2\hat b-t-1}\le0$, since $\lambda\le1$ and $|S|\le 2\hat b-t-1$.
Thus $\gamma_C(y)>0$ only when $C$ is unmarked, $d_C(y)=2$,
and $y\notin Z_C$. 
For $S$ chosen below, each such vertex can be counted as a proposal, as we verify at the end of the proof.
Its weighted contribution $\frac{1}{2\hat b-t-1}$ is at least its credit $\frac{\lambda}{2\hat b-t-1}$.

For each $y\in S$, the degree bound gives $\sum_{C\in\mc A_0}(2-d_C(y))
=(2\hat b-t)-\sum_{C\in\mc A_0}(d_C(y)-1)\ge \hat b-t+d$.
Its additional credits sum to $(2\hat b-t-1)(1-f(y))\frac\lambda{2\hat b-t-1}=\lambda(1-f(y))$.
Summing over $S$, the weighted contribution is therefore at least
$\hat b-t+d+\lambda |S|-\lambda\sum_{y\in S}f(y)
\ge d+|S|+2-\lambda\sum_{y\in S}f(y)$,
since $\hat b-t+\lambda |S|-(|S|+2)=(1-\lambda)(\hat b-2-|S|)\ge0$.
The same bound holds for $t=0$ by the initial count.

\emph{Counting over the components of $\hat G[\hat B]$.}
We first consider the components of $\hat G[\hat B]$ that are Gallai trees. 
Put each isolated vertex and each endpoint of a $P_3$-component into $Y_0(C)$ at every class $C$ where it is eligible.
Since $\hat b-t\ge2$, each isolated vertex contributes at least $2$,
and the two endpoints of each $P_3$-component contribute at least $3$ each, giving at least $6$ for that component.

Now let $H$ be any other component of $\hat G[\hat B]$ that is a Gallai tree. 
Choose an end block with vertex set $Q$ and cut-vertex
$v$, or take $Q=V(H)$ and any $v\in Q$ if there is only
one block.
Let $S=N_Q(v)$ and $N[S]=S\cup N_{H}(S)$.
We show that the choices from $S$ give a weighted contribution of at least $2|N[S]|-\lambda\sum_{y\in S}f(y)$. 

\begin{itemize}
\item If $Q$ is a clique, then $N[S]=Q$.
Since $\hat G[\hat B]$ is $\hat b$-colorable by \cref{lem:4}, we have $|Q|\le \hat b$.
For $|Q|<\hat b$, we have $|S|=|Q|-1$ and
$d_{\hat B}(y)=|Q|-1$ for every $y\in S$, since only $v$ has  a neighbor outside $Q$ in $\hat B$. 
This gives  a contribution of at least $d+|S|+2-\lambda\sum_{y\in S}f(y)=2|Q|-\lambda\sum_{y\in S}f(y)$.
For $|Q|=\hat b$, at most one edge joins $Q$ to $\hat B\setminus Q$,
since $v$ already has $\hat b-1$ neighbors in $Q$ and $d_{\hat B}(v)\le \hat b$.
When $\hat b=2$, every component of $\hat G[\hat B]$ is a path on at most three vertices by
\cref{lem:4}\textup{(ii)}. The $P_3$-components were already handled, so the two vertices of $Q$ form a component.
Thus we may choose $Q$ at every class with $S$ as its candidate set. Its representative contributes
$1$ at each class, so the class weights give a total weighted contribution of $2\hat b$.

\item If $Q$ induces an odd cycle of length at least $5$, then the two vertices $y_1,y_2$ of $S$ are nonadjacent, so we may count the contributions from the two singletons separately.
In particular, if both vertices are eligible at $C$, then we may put both into $Y_0(C)$. 
Since $d_{\hat B}(y_i)=2$, each $\{y_i\}$ gives a contribution of at least $2+1+2-\lambda f(y_i)=5-\lambda f(y_i)$.
Thus the total weighted contribution is at least
$10-\lambda\sum_{y\in S}f(y)$. 
Note that $|N[S]|=5$.
\end{itemize}

In both cases the weighted contribution is at least
$2|N[S]|-\lambda\sum_{y\in S}f(y)$.
If $t=0$, then $\lambda=0$ and $\lambda\sum_{y\in S}f(y)=0$. Suppose $t>0$, and choose a $\hat b$-clique end block whenever one is available. If $H$ is a complete graph on $Q$ with $|Q|<\hat b$, then choose $v$ maximizing $f(v)$. Since $S=Q\setminus\{v\}$, we have
$\sum_{y\in S}f(y)\le\frac{|Q|-1}{|Q|}\sum_{y\in Q}f(y)$.
If $H$ has no $\hat b$-clique end block and is not a complete graph, then there are two disjoint choices of $S$. If there are several blocks, then choose from two different end blocks. 
If $H$ is an odd cycle of length at least $5$, then choose from two adjacent vertices, whose neighborhoods are disjoint.
Taking the choice with smaller sum gives $\sum_{y\in S}f(y)\le\frac12\sum_{y\in V(H)}f(y)$.
Since $\frac{|Q|-1}{|Q|}\le\frac{\hat b-2}{\hat b-1}$ for $|Q|<\hat b$
and $\frac12\le\frac{\hat b-2}{\hat b-1}$ for $\hat b\ge3$, summing over
the disjoint components shows that the forbidden sets reduce the total
weighted contribution by at most
$\lambda\frac{\hat b-2}{\hat b-1}\sum_{y\in\hat B}f(y)\le\frac{th}{\hat b-1}$.

Now take $\mc A_2$ to be the $t$ unmarked classes with the largest current values of $\wp(C)$. 
By the inequality above, counting them twice gives at least the weighted contribution obtained so far. 
Form a pair $(C,C)$ for each $C\in\mc A_2$ and pair up the classes in $\mc A_0\setminus\mc A_2$ arbitrarily.
Consider each of the $\hat b$ pairs as a color. 
For $y\in \hat B$, its list $L(y)$ consists of colors $(C, C')$  for which $y$ is eligible at both $C$ and $C'$.
Each of the at most $\hat b-d_{\hat B}(y)$ ineligible classes for $y$ rules out at most one color, so  $|L(y)|\ge d_{\hat B}(y)$.

By \cref{thm:degree-choosability}, every component of $\hat G[\hat B]$ that is
not a Gallai tree has an $L$-coloring. Each component $H'$ of
$H-N[S]$ has a vertex $z$ with a neighbor in $N[S]$,
so $|L(z)|\ge d_{\hat B}(z)>d_{H'}(z)$. Hence $H'$ also has an $L$-coloring by \cref{thm:degree-choosability}. 
Put each $L$-colored vertex into $Y_0(C)$ for each class $C$ in its color. 
This adds $2$ per vertex, even for a pair $(C,C)$, since $C$ is then counted twice.

At each $C\in\mc A_0$, every choice of clique representatives gives an independent $Y(C)$.
Indeed, the vertices added at any one class by the $L$-coloring all received the same color, $S$ misses $H-N[S]$, and the two vertices of $S$ in the odd cycle case are nonadjacent.
Each counted proposal $y$ at $C$ also misses $Y(C)$. 
In the clique case, a proposal is counted at $C$ only when no vertex of $S$ is put in $Y_0(C)$. 
In the odd cycle case, $y$ misses the other vertex of $S$. All $L$-colored vertices of its component lie outside $N[S]$.

The total, counting each class in $\mc A_2$ twice, is therefore at least $2|\hat B|-\frac{th}{\hat b-1}$. 
If $t=0$, then no proposals were counted, giving \textup{(i)}. 
If $t>0$, then proposals were counted only at unmarked classes $C$ and only outside $Z_C$, giving \textup{(ii)}.
\end{proof}

\subsection{The final contradiction}
\label{sec:repeated}

\begin{proof}[Proof of \cref{thm:main}]
Suppose that \cref{thm:main} fails. Recall from \cref{sec:minimum} that $\hat k\ge3$ is the least number of colors admitting a counterexample.
Among the $\hat k$-admissible graphs with no equitable $\hat k$-coloring whose order is divisible by $\hat k$, we chose $\hat G$ to minimize first $\hat s=\frac{|\hat G|}{\hat k}$ and then $e(\hat G)$.
For a proper coloring $\varphi$ of $\hat G$, possibly partial, write $\ora{\mc R}(\hat G,\varphi)$ for its recoloring digraph, as in \cref{sec:auxdigraph}.

On the partition $(\hat A,\hat B)$ fixed in \cref{sec:normal}, every extremal almost equitable coloring has at least three accessible classes by \cref{subsec:extremal}. Thus \cref{lem:6}\textup{(i)},
applied to the small class, gives a single-exit family. 
Among all extremal almost equitable colorings on $(\hat A,\hat B)$, choose $\hat\vp$ and a single-exit family $\mc E$ of $\hat\vp$ minimizing $|\mc E|$.

Let $\pa{\mc R}=\ora{\mc R}(\hat G,\hat\vp)$, and let $\widehat{\mc A}$ and $\widehat{\mc B}$ be the families of accessible and inaccessible classes of $\hat\vp$, respectively. Write $\hat A^s$
for its small class. The $\hat a-1$ full classes of $\widehat{\mc A}$ and $\hat A^s$ give $|\hat A|=\hat a\hat s-1$. The $\hat b$ full classes of $\widehat{\mc B}$ and the uncolored vertex give
$|\hat B|=\hat b\hat s+1$.

By \cref{lem:one}, $\hat b\ge2$, so \cref{lem:strict-family} gives $|\mc E|\ge\hat b+1$. If $|\mc E|\ge2\hat b$, let $\mc A_0$ consist of $2\hat b$ members of $\mc E$ and mark one of them. With $t=0$, \cref{lem:20}\textup{(i)} gives $\wp(\mc A_0)\ge2|\hat B|$ without
proposals. Each $T\in\mc A_0$ satisfies $\wp(T)\le\hat s-2$ by \cref{lem:12}\textup{(i)}. 
Thus $2|\hat B|\le\wp(\mc A_0)\le2\hat b(\hat s-2)$, a contradiction.

Thus $|\mc E|\le2\hat b-1$. Use all members of $\mc E$ as the unmarked
classes, and put $t=2\hat b-|\mc E|-1$ and $h=\hat b+|\mc E|+1$, so $0\le t\le\hat b-2$. Let $E$ be the exit of $\mc E$ and choose $z$ witnessing an arc from a member of $\mc E$ to $E$ in $\pa{\mc R}$.
Shift along a  path from $E$ to $\hat A^s$ to obtain $\psi$ (take $\psi=\hat\vp$ if $E=\hat A^s$). By \cref{lem:paths-to-exit}, this preserves every member of $\mc E$. The new small class is a
subset of $E$, so we may move $z$ into it to obtain $\psi_z$.
By \cref{lem:11}\textup{(i)}, both $\psi$ and $\psi_z$ are extremal on $(\hat A,\hat B)$ and have the same accessible colors as $\hat\vp$.

By \cref{lem:6}\textup{(i)} and the minimality of $|\mc E|$, the accessible classes in $\ora{\mc R}(\hat G,\psi_z)$ contain a single-exit family $\mc E_z$ with at least $|\mc E|$ members.
The class from which $z$ moved is now small, so only $|\mc E|-1$ colors of $\mc E$ are full in $\psi_z$. Since every member of $\mc E_z$ is full, mark a color used by a member of $\mc E_z$ and
by no member of $\mc E$. In each coloring, write $C^m$ for the class
of this color.

We count in $\psi$, then use $\hat\vp$ for the upper bound at the unmarked classes and $\psi_z$ for the upper bound at $C^m$.
If $t>0$, then $\hat b\ge3$ and $|\mc E|\le2\hat b-2$, so for each $T\in\mc E$ we may take the forbidden set $Z_T$ of size at most $h$ given by \cref{lem:12}\textup{(ii)} in $\hat\vp$. If $t=0$, set
$Z_T=\emptyset$ for every $T\in\mc E$.
Apply \cref{lem:20} in $\psi$ with $\mc A_0=\mc E\cup\{C^m\}$, where $C^m$ is accessible and each $T\in\mc E$ has the same vertex set as in $\hat\vp$. We obtain the sets $Y_0(C)$, cliques with their candidate sets, proposals, and a set $\mc A_2\subseteq\mc E$ of $t$
repeated classes for which
$\wp(\mc E\cup\{C^m\};\mc A_2)
=\wp(C^m)+\sum_{T\in\mc E}\wp(T)+\sum_{T\in\mc A_2}\wp(T)
\ge2|\hat B|-\frac{th}{\hat b-1}$.

We now bound $\wp(\mc E\cup\{C^m\};\mc A_2)$ from above.
By \cref{lem:12} in $\hat\vp$, each use of an unmarked class contributes at most $\hat s-2$. For the marked class $C^m$, use $\psi_z$. If $C^m$ gained $z$, remove from $Y_0(C^m)$ every neighbor
of $z$. Let $\ell$ be the number removed, taking $\ell=0$ if $C^m$
did not gain $z$. Then $\ell\le d_{\hat B}(z)\le h$ by \cref{lem:14}\textup{(ii)} in $\hat\vp$. The remaining vertices of $Y_0(C^m)$ still have solo neighbors in $C^m$, and the clique choices
remain valid. Since no proposals are counted at $C^m$, \cref{lem:12}\textup{(i)} in $\psi_z$ bounds its contribution after deletion by $\hat s-2$. Each deletion lowers the marked contribution
by $1$, and $C^m$ is counted once. Thus $2|\hat B|-\frac{th}{\hat b-1}
\le\wp(\mc E\cup\{C^m\};\mc A_2)\le2\hat b(\hat s-2)+\ell$.

Using $|\hat B|=\hat b\hat s+1$ and $\ell\le h$, we obtain
$4\hat b+2\le h\left(1+\frac{t}{\hat b-1}\right)
=4\hat b+2-\frac{(|\mc E|-\hat b)(|\mc E|-\hat b+3)}{\hat b-1}
<4\hat b+2$,
where the equality uses $h=\hat b+|\mc E|+1$ and
$t=2\hat b-|\mc E|-1$, and the strict inequality uses
$|\mc E|>\hat b$. This contradiction proves the theorem.
\end{proof}

\subsection*{Acknowledgements}

Ilkyoo Choi was supported by the Hankuk University of Foreign Studies Research Fund, the National Research Foundation of Korea (NRF) grant funded by the Korea government (MSIT) (RS-2025-23324220), Institute for Basic Science (IBS-R029-C1), and the Korea Institute for Advanced Study (KIAS) grant funded by the Korea government.

\subsection*{Declaration of LLM use}
The authors used OpenAI's models to assist with mathematical exploration and argument refinement. 
The authors themselves verified all mathematical arguments, revised the exposition, and take full responsibility for the contents of the article.

\end{document}